\documentclass[11pt]{article}

\usepackage{setspace}
\usepackage[top=2.0cm,bottom=2.0cm,left=2.5cm,right=2.5cm]{geometry}

\usepackage[utf8]{inputenc}
\usepackage{booktabs}
\usepackage{graphicx}
\usepackage{placeins}

\usepackage{hyperref}
\usepackage{amsmath}
\usepackage{amsfonts}
\usepackage{amssymb}
\usepackage{amsthm}
\usepackage{enumitem}
\usepackage{color}	
\usepackage{todonotes}
\usepackage{xcolor}

\newif\ifshowuncert
\showuncertfalse
\newcommand{\uncert}[1]{\ifshowuncert\textcolor{red}{#1}\else#1\fi}

\usepackage[labelformat=simple]{subfig}
\newcommand{\dynh}{3.8cm}          
\newcommand{\densw}{0.235\textwidth} 
\newcommand{\margh}{3.4cm}         

\DeclareMathOperator{\supp}{supp}
\DeclareMathOperator{\var}{Var}
\newcommand{\vari}[1]{\operatorname{var}_{#1}}

\DeclareMathOperator{\divr}{div}

\newtheorem{lem}{Lemma}

\newtheorem{athm}{Theorem}

\newtheorem{prop}{Proposition}

\newtheorem{definition}{Definition}
\theoremstyle{definition}
\newtheorem{assumption}{Assumption}

\theoremstyle{remark}
\newtheorem{rmk}{Remark}

\title{Stationary densities of random maps with additive BV noise:
existence, regularity and certified Ulam approximation}

\author{
  Maria Jos\'e Pacifico\thanks{Instituto de Matem\'atica, Universidade Federal do Rio de Janeiro,
  C.~P.~68.530, CEP~21.945-970, Rio de Janeiro, RJ, Brazil. \texttt{pacifico@im.ufrj.br}.
  M.J.P.\ was partially supported by CAPES--Finance Code 001, CNPq Projeto Universal
  No.\ 404943/2023-3, CNPq-Brazil grant 307776/2019-0 and by the Foundation for Research Support
  of the State of Rio de Janeiro (FAPERJ) grant CNE E-26/200.913/2022(268181).}
  \and
  Ricardo Bioni Liberalquino\thanks{Instituto de Matem\'atica, Universidade Federal do Rio de
  Janeiro, C.~P.~68.530, CEP~21.945-970, Rio de Janeiro, RJ, Brazil.
  \texttt{ricardo.bioni@gmail.com}. R.B.L.\ was partially supported by the Coordena\c{c}\~ao de
  Aperfei\c{c}oamento de Pessoal de N\'{\i}vel Superior (CAPES), Brazil, Finance Code 001.}
  \and
  Isaia Nisoli\thanks{Instituto de Matem\'atica, Universidade Federal do Rio de Janeiro,
  Av.\ Athos da Silveira Ramos 149, Centro de Tecnologia, Bloco C, Cidade Universit\'aria, Rio de
  Janeiro, Brazil; Department of Mathematics, Hokkaido University, N10 W8, Kita-ku, Sapporo
  001-0010, Japan; RIES, Hokkaido University, N20 W10, Kita-ku, Sapporo 001-0020, Japan.
  \texttt{nisoli@im.ufrj.br}. I.N.\ was partially supported by the Postgraduate Program in
  Mathematics at UFRJ, CAPES--Finance Code 001, CNPq Projeto Universal No.\ 404943/2023-3,
  CAPES--PRINT No.\ 88881.311616/2018-00, and CAPES--STINT No.\ 88887.155746/2017-00.}
}

\date{}

\begin{document}
\maketitle

\begin{abstract}
We consider maps of the torus perturbed by additive noise of a fixed size whose density is of bounded variation, such as uniform noise on a box. With no expansion or hyperbolicity assumption on the map, the noise sends every integrable density to a density of bounded variation. This gives the existence of stationary densities and, in every dimension, explicit bounds in $L^1$ on the error of the Ulam discretization of the annealed transfer operator. Combined with a coarse-fine recursion, these bounds reduce the proof that the operator is mixing to a finite computation, after which the stationary density is computed with a certified error in $L^1$.
We apply the method in dimension two, with uniform noise, to the H\'enon map and to two models of Poincar\'e maps of Lorenz flows: a Lorenz-like map and a contracting Lorenz map.\end{abstract}

\section{Introduction}

We consider random dynamical systems of the form
\begin{equation}\label{eq:system}
  X_{n+1}=\pi\!\bigl(T(X_n)+\Omega_n\bigr),
\end{equation}
where $T\colon M\to M$ is a map of the torus $M=\mathbb{T}^d$, $(\Omega_n)_{n\ge 0}$ is an
i.i.d.\ sequence of random variables with density $\rho_\xi$, and
$\pi\colon\mathbb{R}^d\to\mathbb{T}^d$ is the canonical projection.
The annealed transfer operator $L_\xi$ of~\eqref{eq:system} describes the evolution of the law of
the process: if $\mu$ is the law of $X_0$ and $\Omega_0$ is independent of $X_0$, then $L_\xi\mu$ is
the law of $X_1=\pi(T(X_0)+\Omega_0)$.
It factorizes as $L_\xi=N_\xi L_T$, where $L_T$
is the Perron--Frobenius operator of $T$ and $N_\xi f=\rho_\xi*f$; the convolution turns every
probability measure into a density at least as regular as $\rho_\xi$, and when $L_\xi$ is mixing
the random system has a unique stationary measure, absolutely continuous with respect to
Lebesgue measure.

We take $\rho_\xi$ of bounded variation, a class that contains uniform noise on a box, the
example we have in mind, and piecewise smooth densities, while the classical theory assumes
smooth noise~\cite{Kifer1986,LasotaMackey1994,Baladi2001}.
The regularization is then weaker, and stationary densities need not be continuous, but it is
enough for what follows: $L_\xi$ maps $L^1$ into $BV$, which gives the existence of stationary
densities.
A function of bounded variation is Lipschitz in mean: its translates satisfy
$\|f(\cdot+h)-f\|_{L^1}\leq\sum_{i=1}^d|h_i|\,\vari{i}(f)$, where $\vari{i}$ is the variation in the
direction $e_i$, and this is what gives explicit
bounds in $L^1$ on the error of an approximation, such as those of Theorem~\ref{thm:ulam}.

The stationary measure determines the frequency with which typical random orbits visit the
regions of the torus and, by the ergodic theorem, the averages of observables along them.
The aim of this paper is to compute it with a certified error, that is, with an enclosure of
the error in $L^1$ proved by the computation itself; visitation frequencies and averages of
bounded observables then come with certified bounds as well.

The noise is part of the model: the object of study is the random
system~\eqref{eq:system} with noise of a fixed positive size, and the sizes of
Section~\ref{s:examples}, from $\xi=\tfrac{13}{128}$ to $\xi=\tfrac{77}{128}$ on tori of side one
and two, are not small.
Random dynamical systems are natural models in applied science, where the fluctuations a model
neglects need not be small, and even when the deterministic map is stochastically stable the
behaviour of the random system at a fixed positive size of the noise is of interest in itself:
the minimal invariant sets of random maps with bounded noise can change discontinuously with a
parameter~\cite{LambEtAl2015}, and noise-induced chaos in a random logistic map with bounded noise
appears through bifurcations at positive noise size~\cite{SatoEtAl2018}.
In noise-induced order the Lyapunov exponent passes from positive to negative as the size of the
noise grows; this is proved with computer assistance for a model of the Belousov--Zhabotinsky reaction~\cite{GalatoloEtAl2020a}, with at least three
changes of sign for a Lasota--Mackey map~\cite{ChiharaEtAl2022}, guaranteed by a criterion
that can be checked in practice in~\cite{Nisoli2023}, and established for fibre-contracting skew
products over a non-uniformly expanding base, the contracting Lorenz map among them,
in~\cite{BlumenthalNisoli2022}; the pseudoperiodic behaviour that accompanies it is related to
the resonances of the annealed transfer operator in~\cite{SatoNisoli2026}.
Stochastic stability is the question of the limit: the stationary measures under noise of small
amplitude converge, as the amplitude tends to zero, to the physical measure of the deterministic
map.
The results that prove it, recalled below, are perturbative from zero noise: a property of the
deterministic map, such as expansion along its typical orbits, is carried to the random systems
with noise of small enough size, and the statements concern the limit.
The bounds of this paper go the other way, at a fixed size of the noise, and do not bound the
distance to the physical measure; the regime of small noise is discussed in
Section~\ref{s:discussion}.

\subsection*{Main results}

We state the five principal results of the paper.
Full proofs are given in Sections~\ref{s:regularity}--\ref{s:examples}.

\begin{athm}
\label{thm:A}
Let $\rho\in BV(M)$ and $f\in L^1(\lambda)$.
Then $\rho*f\in BV(M)$ and
\[
  \var(\rho*f)\;\leq\;\var(\rho)\,\|f\|_{L^1}.
\]
Consequently, the annealed transfer operator $L_\xi=N_\xi L_T$
satisfies
\[
  \var(L_\xi f)\;\leq\;\var(\rho_\xi)\,\|f\|_{L^1}
  \qquad\text{for every }f\in L^1(\lambda),
\]
and maps bounded subsets of $L^1(\lambda)$ into bounded subsets
of $BV(M)$.
\end{athm}

Theorem~\ref{thm:A} requires no expansion or hyperbolicity hypothesis on $T$:
the regularization is entirely due to the BV noise and holds for
arbitrary measurable maps satisfying Assumption~\ref{assumption:map} of Section~\ref{s:random}.
Since $BV(M)$ embeds compactly into $L^1(\lambda)$, the operator
$L_\xi$ is compact, and a fixed-point argument immediately yields
the following.

\begin{athm}
\label{thm:B}
Under Assumption~\ref{assumption:map}, the annealed transfer
operator $L_\xi\colon L^1(\lambda)\to L^1(\lambda)$ is compact
and admits at least one fixed point $f_\xi\in L^1(\lambda)$,
$f_\xi\geq 0$, $\|f_\xi\|_{L^1}=1$.
The measure $f_\xi\,d\lambda$ is a stationary probability
measure for the random system~\eqref{eq:system}, absolutely
continuous with respect to Lebesgue measure.
If moreover $L_\xi$ is mixing (Definition~\ref{def:mixing} in Section~\ref{s:regularity}),
then $f_\xi$ is the unique stationary density.
\end{athm}

For the computation we use the Ulam discretization of the transfer
operator~\cite{Ulam1960,Li1976,DingZhou1996}, as in~\cite{GalatoloEtAl2020a}.
The discretization error is controlled through $BV$ and $L^1$ norms alone; the following
estimates do this in every dimension.

\begin{athm}
\label{thm:ulam}
Let $\mathcal{I}_\delta$ be the partition of $M=\mathbb{T}^d$ into the cubes of
side $\delta$ of a uniform grid, let $\pi_\delta$ be the associated Ulam projection,
and let $\vari{i}$ denote the variation in the direction $e_i$ (Section~\ref{s:regularity}).
Assume $\vari{i}(\rho_\xi)<\infty$ for $i=1,\dots,d$.
Then:
\begin{enumerate}
  \item \emph{$L^1$ projection error:}
    $\|(I-\pi_\delta)f\|_{L^1}
    \leq\frac{\delta}{2}\sum_{i=1}^d\vari{i}(f)$
    for all $f\in BV(M)$;
  \item \emph{translation estimate:}
    $\|\tau_v\rho_\xi-\rho_\xi\|_{L^1}
    \leq\sum_{i=1}^d|v_i|\vari{i}(\rho_\xi)$
    for all $v\in\mathbb{R}^d$;
  \item \emph{BV regularization:}
    $\vari{i}(N_\xi f)
    \leq\vari{i}(\rho_\xi)\,\|f\|_{L^1}$
    for all $f\in L^1(M)$ and every $i$;
  \item \emph{smoothing of the projection error:}
    $\|N_\xi(I-\pi_\delta)f\|_{L^1}
    \leq\frac{\delta}{2}\sum_{i=1}^d\vari{i}(\rho_\xi)\,\|f\|_{L^1}$
    for all $f\in L^1(M)$.
\end{enumerate}
Consequently, with
$\theta_\delta:=\frac{\delta}{2}\sum_{i=1}^d\vari{i}(\rho_\xi)$,
\[
  \|(I-\pi_\delta)N_\xi\|_{L^1\to L^1}\leq\theta_\delta,
  \qquad
  \|N_\xi(I-\pi_\delta)\|_{L^1\to L^1}\leq\theta_\delta.
\]
For the uniform density on $[-\xi/2,\xi/2]^d$, $\theta_\delta=d\,\delta/\xi$.
\end{athm}

The estimates of Theorem~\ref{thm:ulam} are the input of a coarse-fine recursion, after~\cite{GalatoloEtAl2020a,GalatoloEtAl2023}, which bounds the powers of $L_\xi$ on
$V=\{f\in L^1:\int f\,d\lambda=0\}$ from the computed norms of the powers of the Ulam
discretization $L_{\delta_0,\xi}=\pi_{\delta_0}N_\xi\pi_{\delta_0}L_T\pi_{\delta_0}$ on one
coarse grid (Proposition~\ref{prop:coarsefine}).
When this recursion certifies a contraction, the stationary density can be computed to
any precision.

The intuition behind this strategy is that, when the side of the cells is comparable
to the size of the noise, the discretized operator already sees all the information about the
dynamics of the system.
For a deterministic map this is the content of a Lasota--Yorke inequality: in a finite number of
steps, features of a density at every scale, however small, become visible to a discretization
with cells of a fixed size.
With noise this happens in one step, since $L_\xi$ sends the Dirac mass at $x$ to the noise kernel
$\rho_\xi$ translated to $T(x)$, a density whose variation is $\var(\rho_\xi)$ whatever the scale of
the measure it came from.
In our setting it takes the form of the estimates of Theorem~\ref{thm:ulam}, in which the error
of the discretization is measured by $\theta_\delta$.
The parallel is with a multiresolution analysis: the functions constant on the cells of the nested
dyadic grids are the approximation spaces of the Haar wavelets,
$\pi_\delta$ is the projection onto them, and $I-\pi_\delta$ keeps the details of a density at
scales below $\delta$; the estimate $\|N_\xi(I-\pi_\delta)\|_{L^1\to L^1}\leq\theta_\delta$ says that
one step of the noise reduces these details to an $L^1$ norm at most $\theta_\delta$ times the norm
of the density.

\begin{athm}
\label{thm:computability}
Let $\delta_0$ be the side of a coarse grid, $C_0=1$ and $C_i\geq\|L_{\delta_0,\xi}^i|_V\|_{L^1}$
for $i\geq1$, and let $F_0=F_1=1$ and
\[
  F_{n+1}:=C_n+\theta_{\delta_0}F_n
  +\theta_{\delta_0}\sum_{i=0}^{n-1}C_i\bigl(F_{n-1-i}+F_{n-i}\bigr),
  \qquad n\geq1.
\]
If $F_k<1$ for some $k\geq1$, then $L_\xi$ is mixing, its stationary density $f_\xi$ is
unique, and for every grid of side $\delta=2^{-m}\delta_0$, $m\geq0$,
\[
  \|f_\xi-f_{\delta,\xi}\|_{L^1}\leq3\,\Sigma\,\theta_\delta,
  \qquad
  \Sigma:=\frac{1}{1-F_k}\sum_{j=0}^{k-1}F_j ,
\]
where $f_{\delta,\xi}$ is a stationary density of $L_{\delta,\xi}$; the constant $\Sigma$
does not depend on $\delta$, and $\theta_\delta\to0$ as $\delta\to0$.
\end{athm}

Theorem~\ref{thm:computability} is an abstract computability result: as soon as the
condition $F_k<1$ is established, whether by a priori estimates or by an a posteriori
computation, with explicit constants, the stationary density can be approximated in $L^1$
to any prescribed precision, given enough computational power, by refining the grid.
The hypothesis is checked by a finite computation on the coarse grid, and the bound
holds on every finer grid; the error of a density computed on the fine grid is then
bounded through its residuals (Proposition~\ref{prop:l1error}).
Theorem~\ref{thm:computability} plays, for the stationary density of a system with additive BV noise, the
role that~\cite[Corollary~A.17 and Theorem~A.18]{Nisoli2026} play for the discrete
spectrum of a transfer operator satisfying a Lasota--Yorke inequality: there, a bound
certified at a coarse level of the discretization, together with a strong-to-weak bound on
the discretization error, gives the convergence of the spectral projectors on every finer
level, so that the isolated eigenvalues, eigenvectors and
spectral projectors are approximated to arbitrary precision.
What is specific to additive noise of bounded variation is that the estimates of
Theorem~\ref{thm:ulam} involve the noise alone, with no hypothesis on $T$, in particular no
Lasota--Yorke inequality for the deterministic map; the computation needs neither a known
invariant density nor a spectral gap of $L_T$, the contraction being certified a posteriori on
the coarse grid.

\begin{rmk}\label{rem:logical_order}
Theorem~\ref{thm:A} supplies the estimate used in every subsequent proof;
Theorem~\ref{thm:B} follows from it by compactness;
Theorem~\ref{thm:ulam} combines it with an inequality on cubes (Lemma~\ref{lem:cube});
Theorem~\ref{thm:computability} combines Theorem~\ref{thm:ulam} with the coarse-fine recursion.
Every quantity entering the bounds of Section~\ref{s:algorithm} is a parameter of the
discretization or is computed from the Ulam matrix with directed rounding
(Section~\ref{ss:computation}).
\end{rmk}

\textbf{Applications.}
Section~\ref{s:examples} applies Theorem~\ref{thm:computability} to random perturbations of the H\'enon
map, of a Lorenz-like map with contracting fibres and of a contracting Lorenz map, with uniform
noise on the square $[-\xi/2,\xi/2]^2$.
The matrix of the deterministic part is enclosed in interval arithmetic, every floating-point
product carries an a priori bound on its rounding error, and every bound is rounded upward
(Section~\ref{ss:computation}).
For ten pairs of map and noise size the computed density on the grid of side
$2^{-12}$ (Lorenz maps) or $2^{-11}$ (H\'enon) is certified within $L^1$ distance between
$6.61\times10^{-3}$ and $0.261$ of the stationary density (Table~\ref{tab:bounds});
for H\'enon at $\xi\in\{\uncert{\tfrac{13}{128}},\uncert{\tfrac{51}{256}}\}$ the recursion from the
coarse grids we used does not certify a contraction.
The computations of Section~\ref{s:examples}, made with the package RigorousUlam2D.jl~\cite{Nisoli2026c}, prove the following.

\begin{athm}
\label{thm:cap}
For each of the ten pairs of map and noise size $\xi$ listed in Table~\ref{tab:bounds},
the corresponding random map of Section~\ref{s:examples} with uniform noise
on $[-\xi/2,\xi/2]^2$ has a mixing annealed transfer operator $L_\xi$, hence a unique stationary
density $f_\xi$, and the density $\tilde f$ computed on the grid of depth $12$ satisfies
$\|f_\xi-\tilde f\|_{L^1}\leq b$, where $b$ is the smaller of the two entries in the last
two columns of the corresponding row of Table~\ref{tab:bounds}.
The density $\tilde f$ of each row is the one stored in the file listed for that row in
Section~\ref{ss:data}, in the dataset~\cite{PacificoEtAl2026}.
\end{athm}

\begin{table}[htbp]\centering
\caption{Certified bounds at depth $12$, computed with RigorousUlam2D.jl~\cite{Nisoli2026c}. Every number is an upper bound rounded upward
to three digits. $\varepsilon_1$, $\varepsilon_2$ are the residuals of the computed density
$\tilde f$ of Proposition~\ref{prop:l1error}; ``direct'' bounds $\|f_\xi-\tilde f\|_{L^1}$ by
part~(1) with $\Sigma_P=\Sigma$, and ``swapped'' by part~(2).}
\label{tab:bounds}
\footnotesize\setlength{\tabcolsep}{4pt}
\begin{tabular}{llrrrrrrr}
map & $\xi$ & coarse depth & $\Sigma_V$ & $\Sigma$ & $\varepsilon_1$ & $\varepsilon_2$ & direct & swapped \\ \hline
Lorenz-like & $77/128$ & 8 & $3.82$ & $4.11$ & $7.72\times10^{-12}$ & $6.11\times10^{-10}$ & $0.0101$ & $6.68\times10^{-3}$ \\
Lorenz-like & $51/128$ & 8 & $5.17$ & $6.22$ & $7.54\times10^{-12}$ & $5.44\times10^{-10}$ & $0.0229$ & $0.0153$ \\
Lorenz-like & $51/256$ & 9 & $6.87$ & $9.07$ & $7.35\times10^{-12}$ & $2.66\times10^{-10}$ & $0.0667$ & $0.0445$ \\
Lorenz-like & $13/128$ & 10 & $8.10$ & $11.9$ & $7.27\times10^{-12}$ & $1.35\times10^{-10}$ & $0.171$ & $0.114$ \\
Contracting Lorenz & $77/128$ & 8 & $3.79$ & $4.07$ & $1.47\times10^{-11}$ & $6.34\times10^{-10}$ & $9.92\times10^{-3}$ & $6.61\times10^{-3}$ \\
Contracting Lorenz & $51/128$ & 8 & $5.61$ & $6.88$ & $1.45\times10^{-11}$ & $5.18\times10^{-10}$ & $0.0253$ & $0.0169$ \\
Contracting Lorenz & $51/256$ & 8 & $6.47$ & $12.9$ & $1.43\times10^{-11}$ & $2.63\times10^{-10}$ & $0.0947$ & $0.0631$ \\
Contracting Lorenz & $13/128$ & 9 & $8.17$ & $27.1$ & $1.42\times10^{-11}$ & $1.34\times10^{-10}$ & $0.391$ & $0.261$ \\
Hénon & $77/128$ & 9 & $6.22$ & $7.22$ & $1.77\times10^{-11}$ & $5.16\times10^{-10}$ & $0.0352$ & $0.0235$ \\
Hénon & $51/128$ & 8 & $8.02$ & $23.9$ & $1.76\times10^{-11}$ & $4.81\times10^{-10}$ & $0.176$ & $0.118$ \\
\end{tabular}

\end{table}

\begin{figure}[tp]\centering
\includegraphics[height=\dynh]{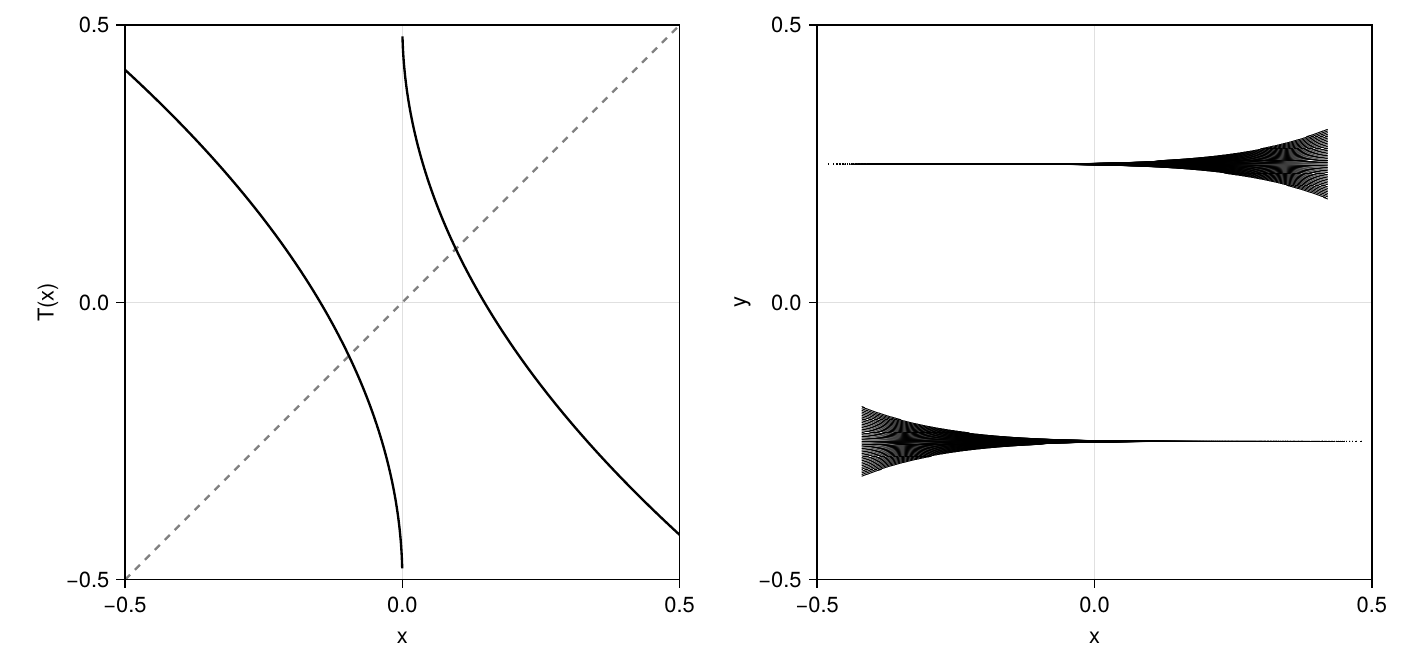}\\[4pt]
\includegraphics[width=\densw]{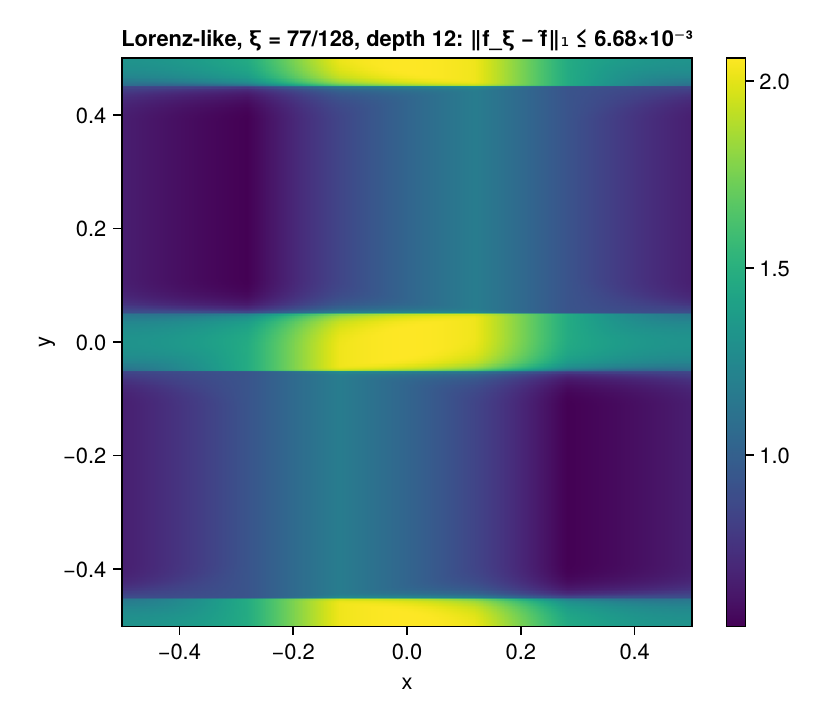}\hfill
\includegraphics[width=\densw]{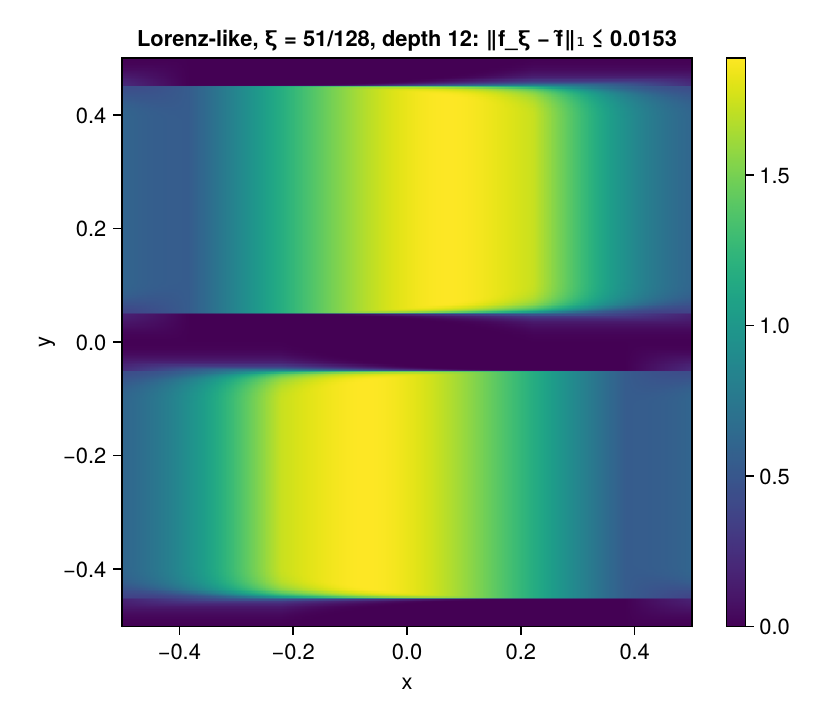}\hfill
\includegraphics[width=\densw]{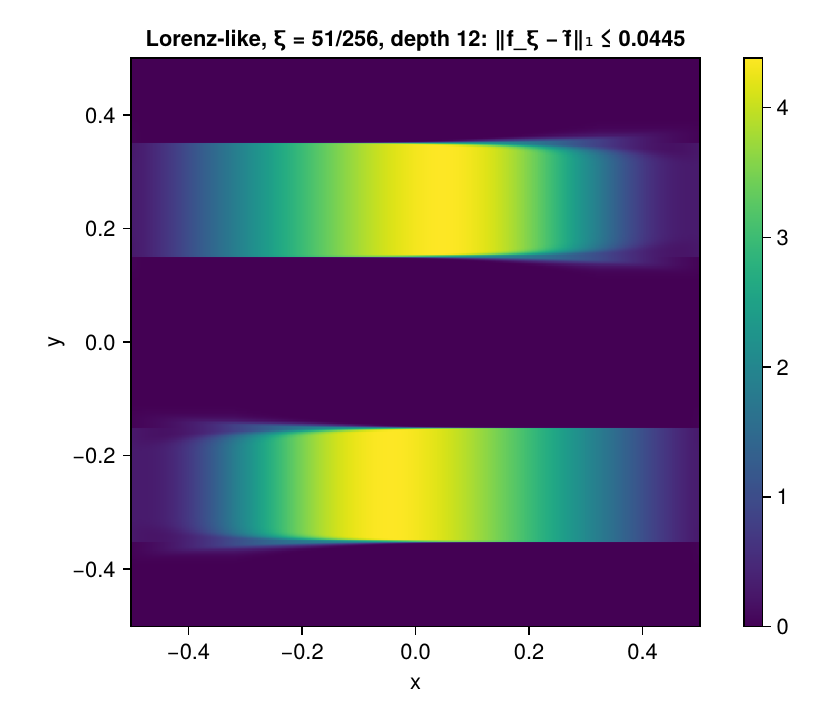}\hfill
\includegraphics[width=\densw]{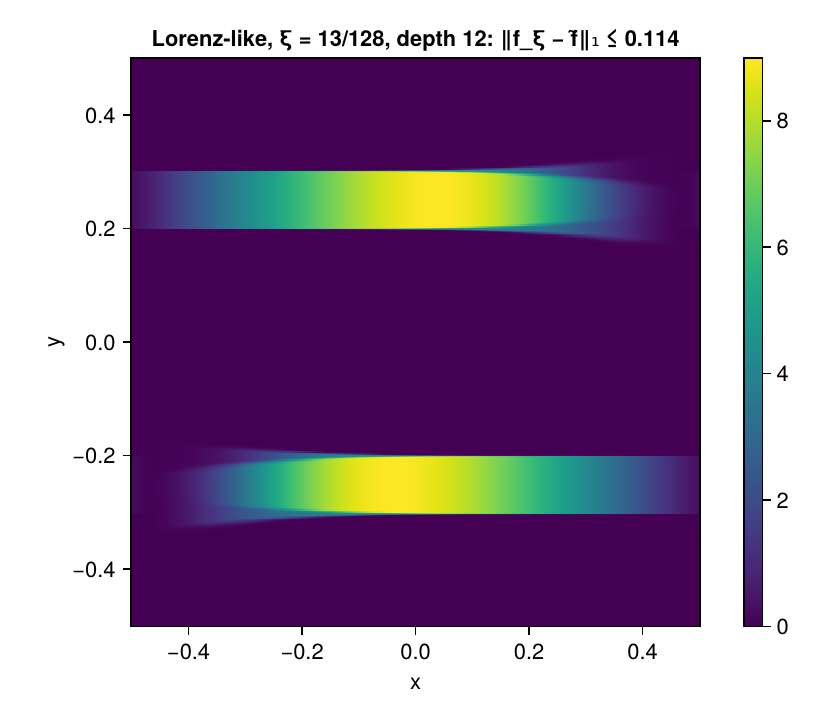}\\[4pt]
\includegraphics[width=0.95\textwidth,height=\margh,keepaspectratio]{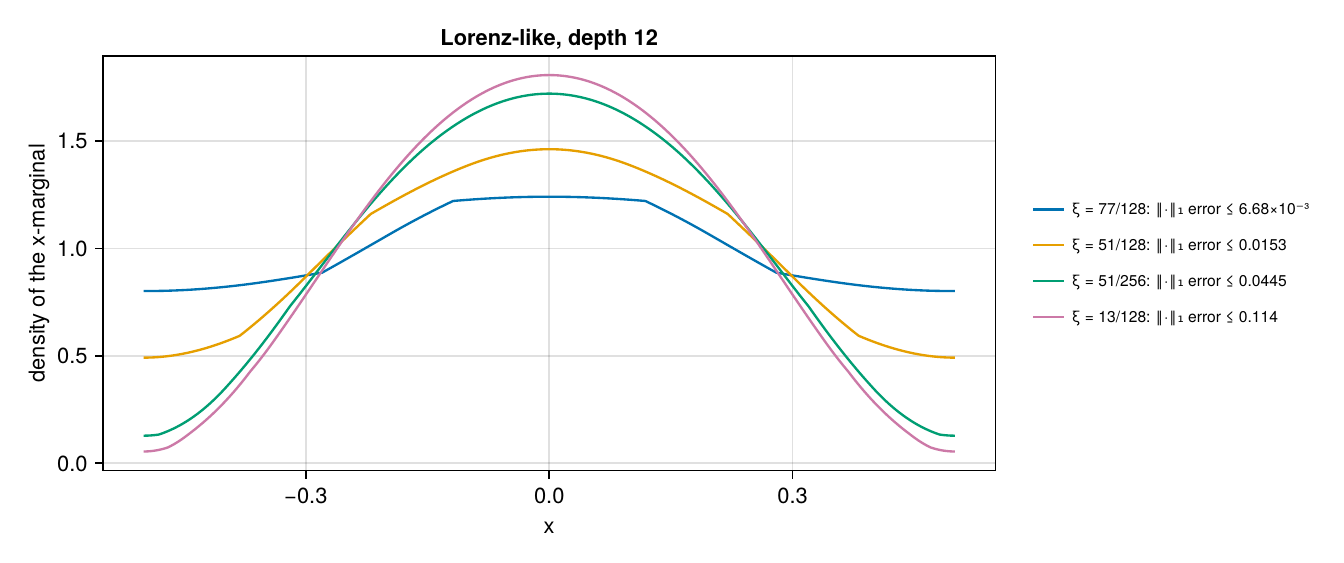}
\caption{The random Lorenz-like map with contracting fibres of Section~\ref{ss:lorenzlike}, with
uniform noise on $[-\xi/2,\xi/2]^2$. Top: the graph of $T$, with the diagonal, and the image under
$F$ of the torus $[-\tfrac12,\tfrac12)^2$, drawn as the images of $41$ horizontal segments.
Middle: the densities $\tilde f$ computed at depth $12$ for $\xi=77/128$, $51/128$, $51/256$,
$13/128$; cell masses summed over blocks of $8\times8$ cells and divided by the block area. The
title of each panel gives the certified bound on $\|f_\xi-\tilde f\|_{L^1}$
(Table~\ref{tab:bounds}). Bottom: the densities of the $x$-marginals of the $\tilde f$;
integrating out $y$ is a contraction of $L^1$, so the same bounds hold for the marginals.}
\label{fig:dens_lorenzlike}\label{fig:overview_lorenzlike}
\end{figure}

\begin{figure}[tp]\centering
\includegraphics[height=\dynh]{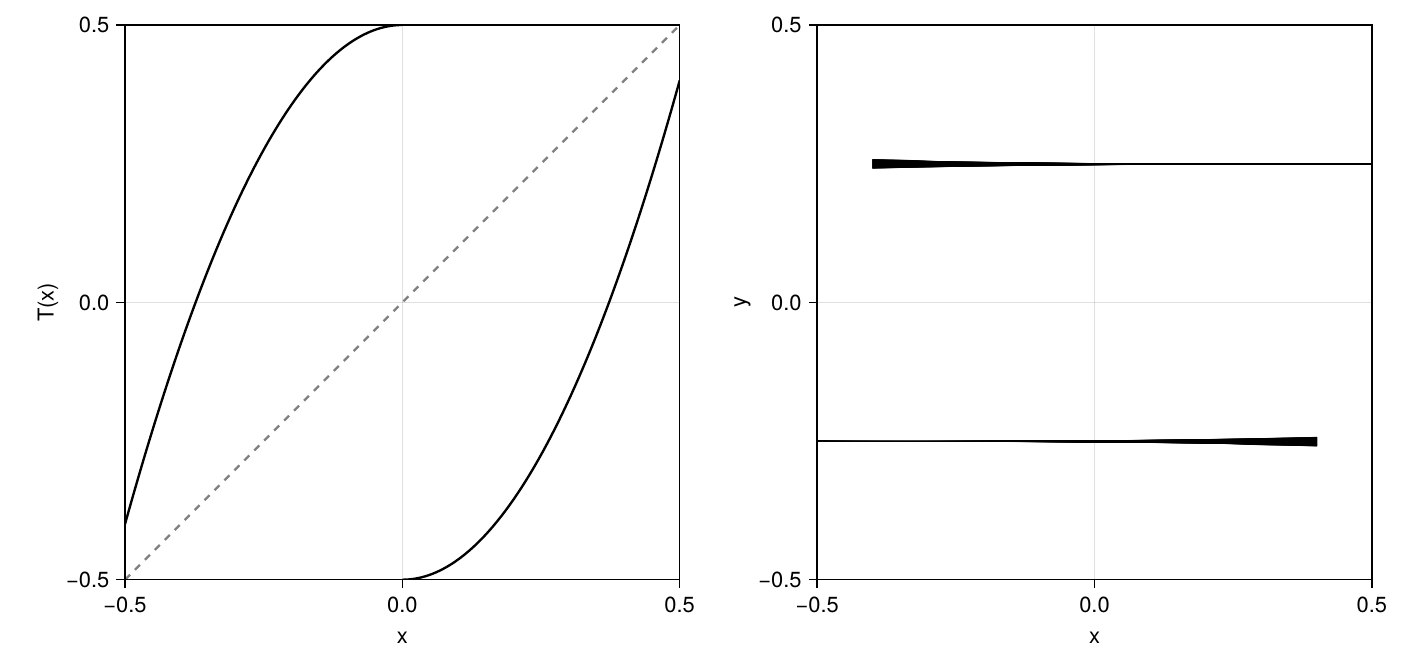}\\[4pt]
\includegraphics[width=\densw]{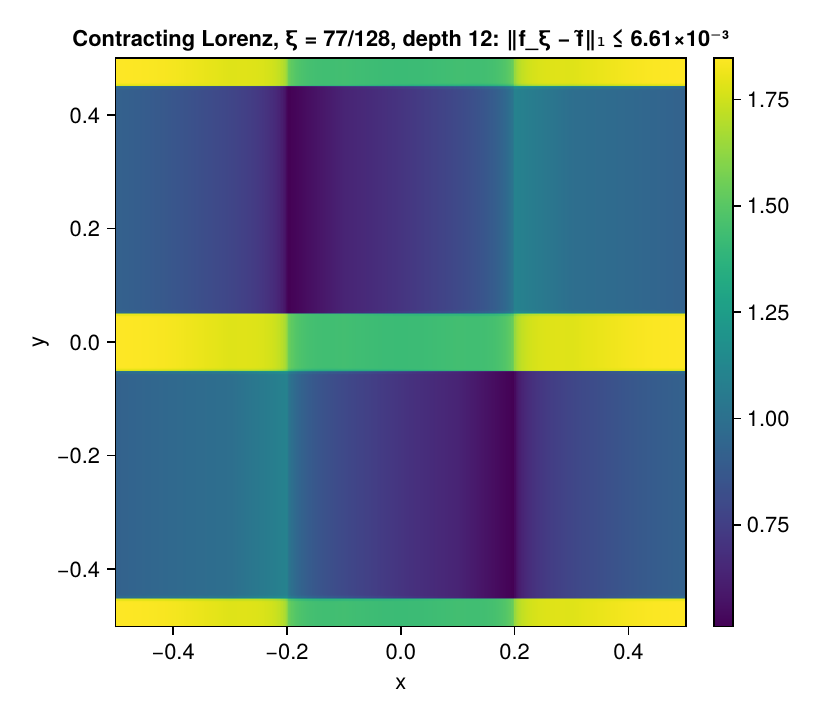}\hfill
\includegraphics[width=\densw]{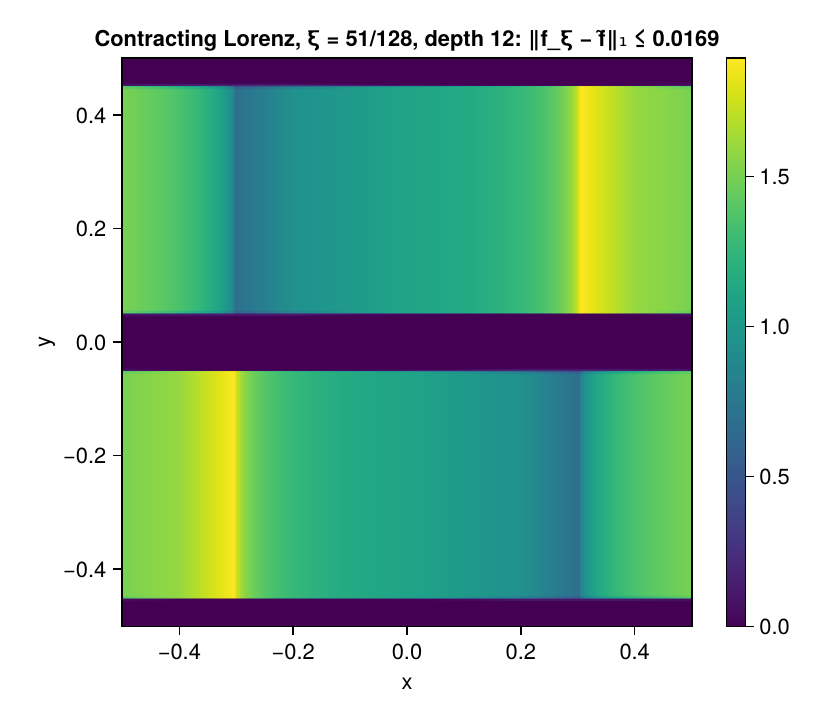}\hfill
\includegraphics[width=\densw]{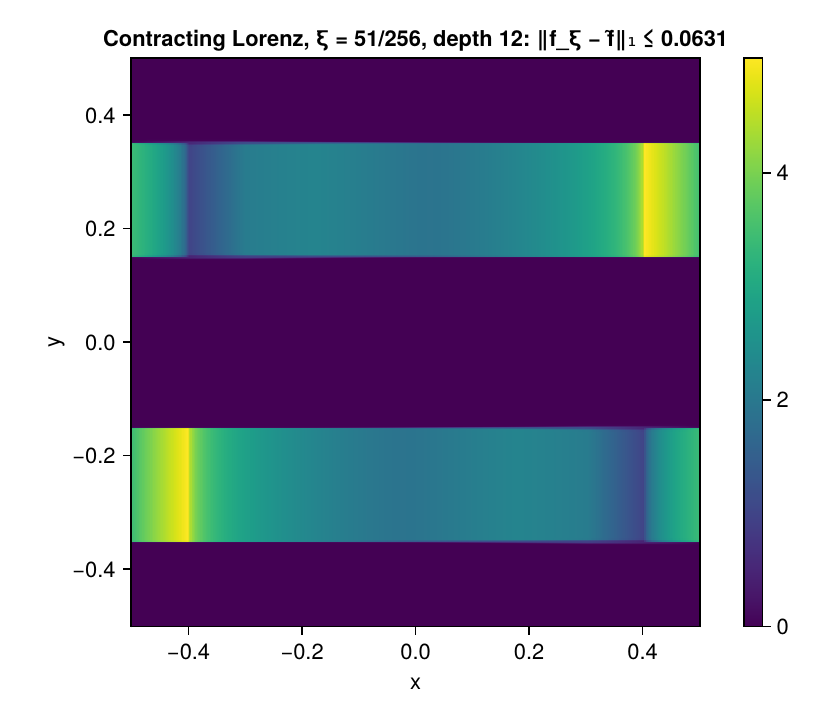}\hfill
\includegraphics[width=\densw]{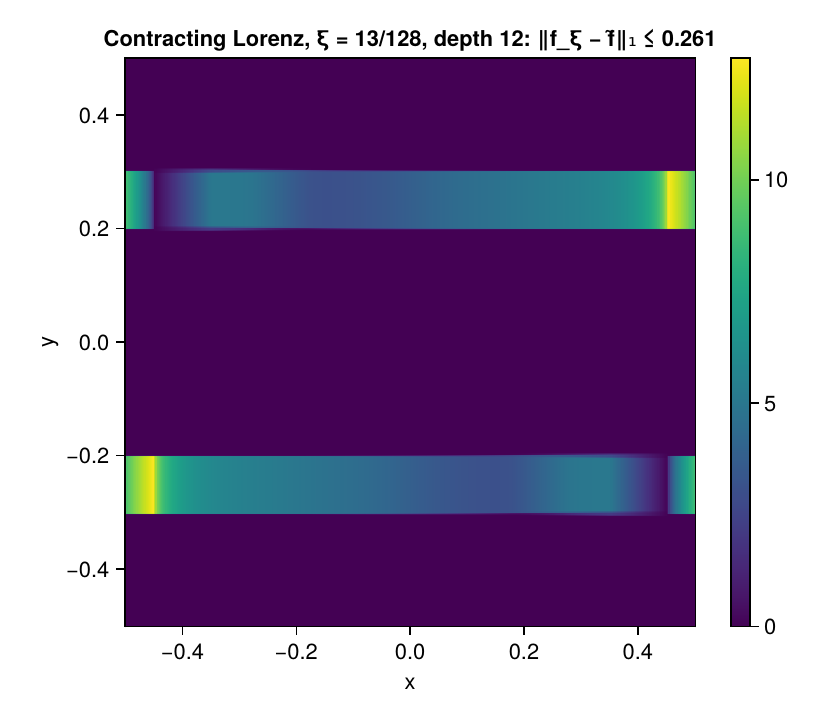}\\[4pt]
\includegraphics[width=0.95\textwidth,height=\margh,keepaspectratio]{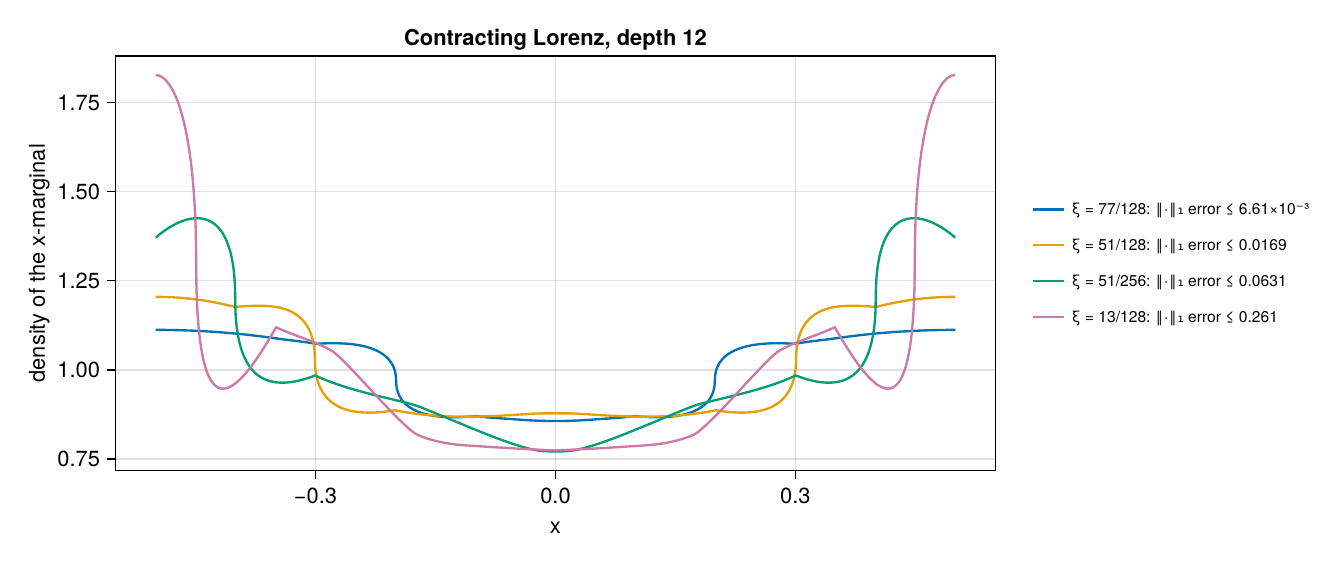}
\caption{The random contracting Lorenz map of Section~\ref{ss:clorenz}, with uniform noise on
$[-\xi/2,\xi/2]^2$. Top: the graph of $T$, with the diagonal, and the image under $F$ of the
torus $[-\tfrac12,\tfrac12)^2$, drawn as the images of $41$ horizontal segments. Middle: the
densities $\tilde f$ computed at depth $12$ for $\xi=77/128$, $51/128$, $51/256$, $13/128$, as in
Figure~\ref{fig:dens_lorenzlike}. Bottom: the densities of the $x$-marginals of the $\tilde f$,
with the same certified bounds.}
\label{fig:dens_clorenz}\label{fig:overview_clorenz}
\end{figure}

\begin{figure}[tp]\centering
\includegraphics[width=0.31\textwidth]{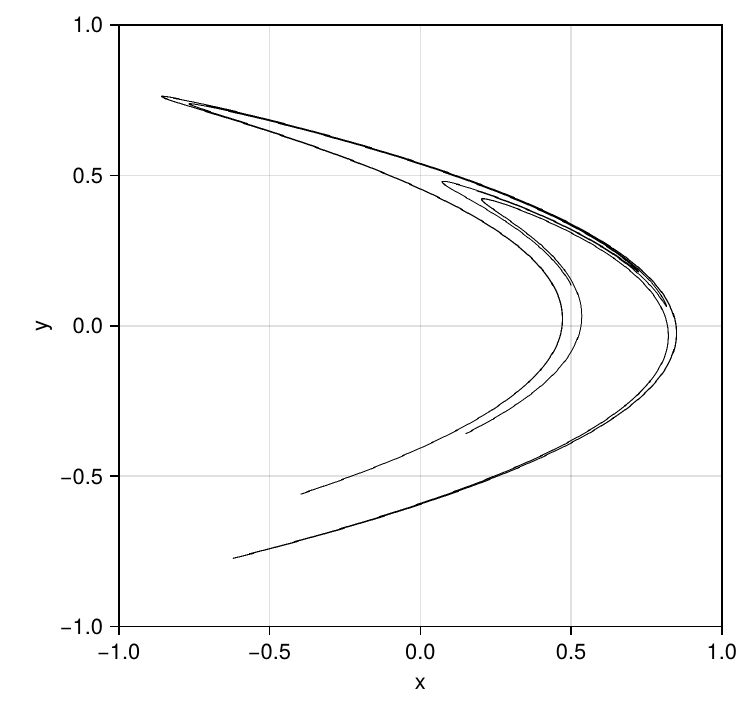}\hfill
\includegraphics[width=0.31\textwidth]{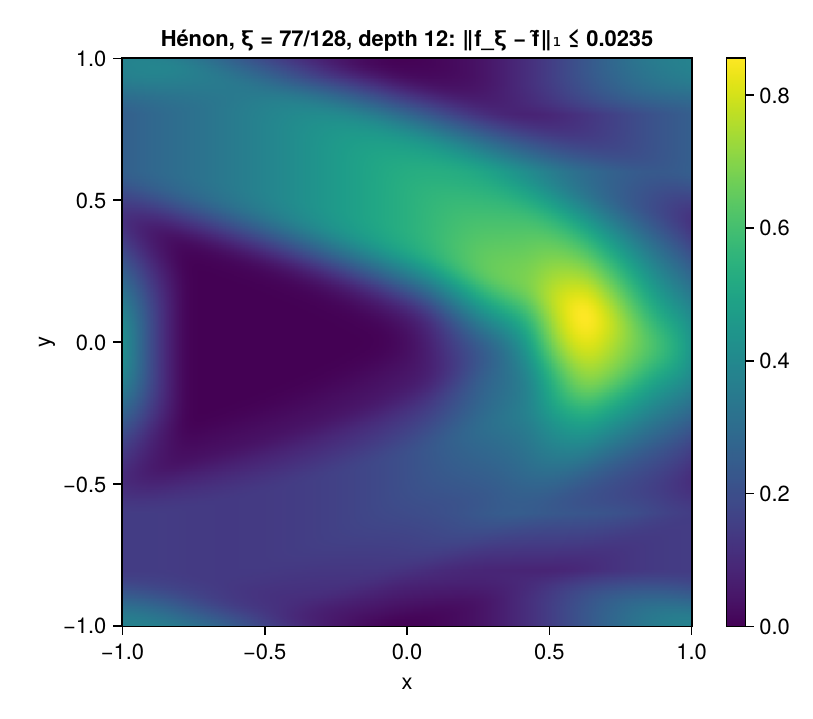}\hfill
\includegraphics[width=0.31\textwidth]{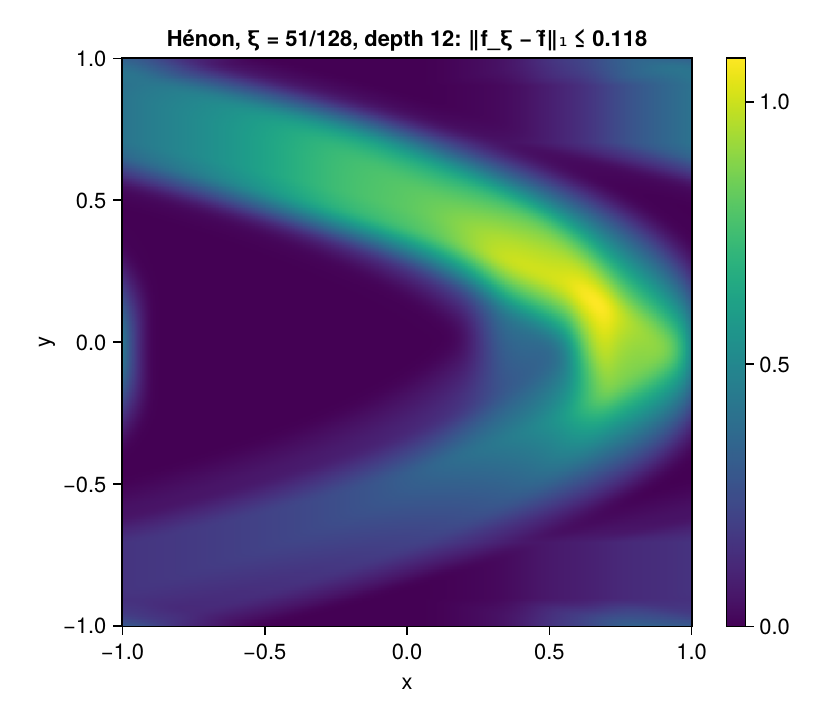}
\caption{The random H\'enon map of Section~\ref{ss:henon}, with uniform noise on
$[-\xi/2,\xi/2]^2$. Left: an orbit of $F$ on $[-1,1]^2$, $2\times10^5$ points after a transient of
$10^3$ iterates. Centre and right: the densities $\tilde f$ computed at depth $12$ for
$\xi=77/128$ and $51/128$, as in Figure~\ref{fig:dens_lorenzlike}.}
\label{fig:dens_henon}\label{fig:overview_henon}
\end{figure}

Figures~\ref{fig:dens_lorenzlike}, \ref{fig:dens_clorenz} and~\ref{fig:dens_henon} show, for
each map, its dynamics and the densities computed at every noise size of the table.

\begin{figure}[htbp]\centering
\includegraphics[height=5.2cm]{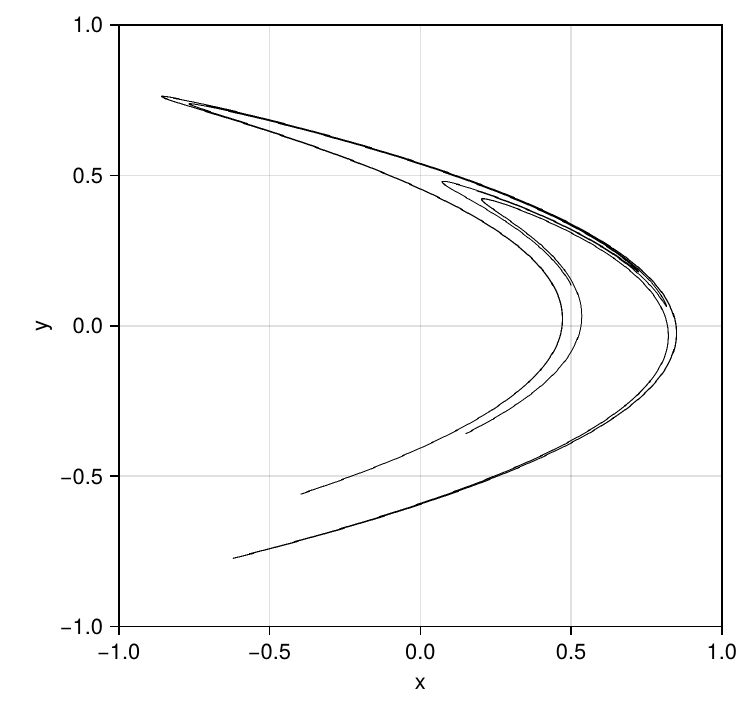}\qquad
\includegraphics[height=5.2cm]{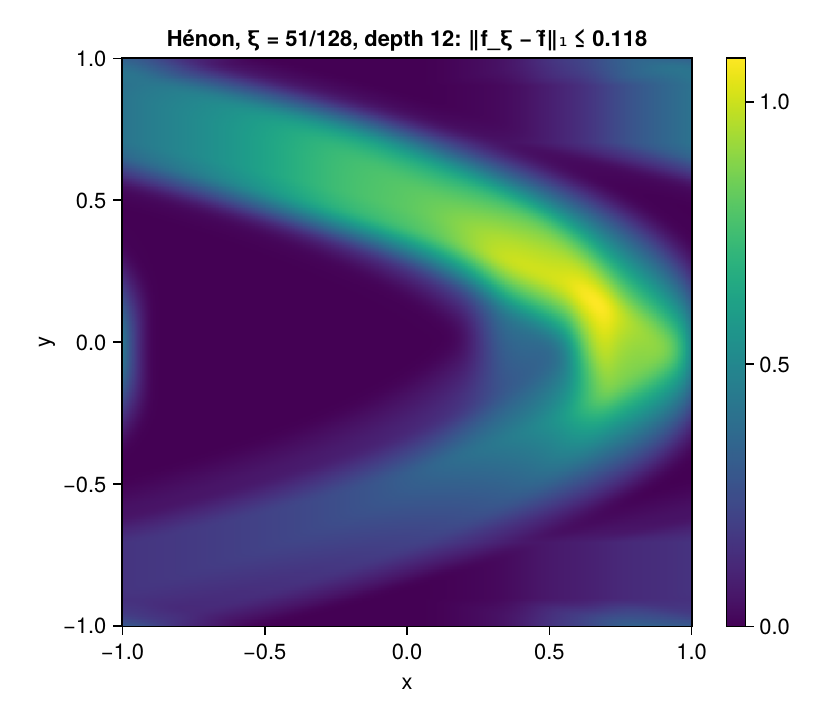}
\caption{The H\'enon map of Section~\ref{ss:henon}, with the computed density at the smallest noise size of Table~\ref{tab:bounds}, $\xi=51/128$. Left: an orbit of $F$ on $[-1,1]^2$, $2\times10^5$ points after a transient of $10^3$ iterates. Right: the density $\tilde f$ computed at depth $12$, its cell masses summed over blocks of $8\times8$ cells and divided by the block area; the title gives the certified bound on $\|f_\xi-\tilde f\|_{L^1}$.}
\label{fig:overview_henon}
\end{figure}

\textbf{Relation to the literature.}
Ulam proposed to approximate the invariant density of a map by the fixed vector of a
finite-rank discretization of its transfer operator~\cite{Ulam1960}; the convergence of this
approximation was proved for piecewise expanding maps of the interval in~\cite{Li1976} and for
maps in higher dimension in~\cite{DingZhou1996}.
Bounding the error of the approximation, and not only proving its convergence, was explored
for piecewise expanding maps in~\cite{Liverani2001} and developed into a general scheme
in~\cite{GalatoloNisoli2014}, where the bound follows from a statement on the approximation of fixed points of
operators; in dimension two, the physical measure of Lorenz-like maps with a contracting
foliation is computed with a certified error in~\cite{GalatoloNisoli2016}.
The isolated eigenvalues of the transfer operator of a piecewise expanding map of the interval
are stable under small random perturbations, Ulam's discretization among them~\cite{BlankKeller1997};
for random systems, \cite{GalatoloEtAl2016a} computes with a certified error the stationary measure and the
rate of convergence to equilibrium of iterated function systems.

The direct precursor of this paper is~\cite{GalatoloEtAl2020a}, a computer-assisted proof of noise
induced order for a one-dimensional map with additive noise.
The proof rests on a certified approximation in $L^1$ of the stationary density, obtained from
explicit estimates for the Ulam discretization of the annealed transfer operator and from a
coarse-fine strategy, which transfers the contraction computed for a discretization on a
coarse partition to the discretizations on finer partitions and to the operator itself; the
strategy is set in a general framework in~\cite{GalatoloEtAl2023}.
In dimension one, the regularization by noise of bounded variation, on which these estimates
rest, is studied in~\cite{Nisoli2023}, where it gives a criterion for noise induced order
that can be checked in practice, and the method is applied in~\cite{BioniLiberalquinoEtAl2018} to a random
dynamical system related to models of associative memory.
The present paper carries the method of~\cite{GalatoloEtAl2020a} to maps of the torus of any dimension
with noise of bounded variation: the regularization and the Ulam estimates hold in every
dimension, and the computations are carried out in dimension two, a step towards
computer-assisted proofs for random dynamical systems in dimension higher than one.

Stochastic stability is proved for H\'enon-like maps with small Jacobian, at the parameters
of a set of positive Lebesgue measure~\cite{BenedicksViana2006}, and for one-dimensional
contracting Lorenz maps whose critical values have exponentially growing derivative and slow
recurrence to the discontinuity, conditions that hold at the parameters of a set of positive
measure, and for the flows that generate them~\cite{Metzger2000}.
For non-uniformly expanding maps, with or without critical or singular points, it follows from
properties of the random system itself: expansion along almost every random orbit, and a bound,
uniform in the amplitude of the noise, on the tail of the distribution of the first time at
which a random orbit has accumulated expansion, an exponential bound being more than
enough~\cite{AlvesAraujo2000,AlvesVilarinho2010}; for diffeomorphisms with a dominated
splitting whose centre-stable direction is mostly contracting, expansion along the
centre-unstable direction for almost every random orbit is necessary and
sufficient~\cite{AlvesEtAl2007}.
The convergence is in the weak-$*$ topology in~\cite{BenedicksViana2006,AlvesAraujo2000,AlvesEtAl2007},
in $L^1$ in~\cite{AlvesVilarinho2010}, and, for additive noise, in bounded variation for the
one-dimensional maps of~\cite{Metzger2000}; no rate is given.
The sets of parameters in these results are not explicit, so the theorems do not say whether a
given parameter, such as those of Section~\ref{s:examples}, belongs to them; for H\'enon-like maps
we know of no certified approximation of the physical measure.

For noise of bounded support, as in this paper, the random system is also described by the
set-valued map that sends a point to the set of its images under all realisations of the noise;
when the noise has a density that does not vanish on its support, the supports of the ergodic
stationary measures are the minimal invariant sets of this map~\cite{Araujo2000,ZmarrouHomburg2007}.
When some iterate of the transition probability has a density that depends continuously on the
point in $L^1$, there are finitely many ergodic stationary measures, all absolutely continuous, and
the annealed transfer operator is eventually compact~\cite{BarrientosEtAl2022}.
Bifurcations of
random maps with additive bounded noise have been characterised through these sets and through
the dichotomy spectrum~\cite{CallawayEtAl2017,SatoEtAl2018}; for the H\'enon
map with additive noise supported on a disc they were studied numerically in~\cite{LambEtAl2025},
through a finite-dimensional map whose invariant manifolds describe the boundaries of the minimal
invariant sets~\cite{KourliourosEtAl2023,LambEtAl2023}.
The method of this paper approximates the stationary density on such a set, with an explicit
bound on the error in $L^1$.

With the spectral enclosures of~\cite{BlumenthalEtAl2025,Nisoli2026}, the same scheme can be
used in further work to enclose the isolated eigenvalues of the annealed transfer operator and to
compute diffusion coefficients.
Linear response of the stationary density to a perturbation of the map or of the noise is proved
in dimension one for additive noise with a density of bounded variation~\cite{GalatoloGiulietti2019},
and it is computed with certified error bounds in~\cite{BahsounEtAl2018,NisoliTaylorCrush2023}; for
finite-state Markov chains, such as Ulam discretizations, the response of the stationary vector is
given by the fundamental matrix~\cite{Lucarini2015}, and perturbations optimizing it are studied
in~\cite{AntownEtAl2018,GutierrezEtAl2025}.
For Ulam's method the response is harder to approximate, since the derivative of a function of
bounded variation is a measure; a certified
computation of the linear response for the maps of this paper is left to further work.

\textbf{Organization.}
Section~\ref{s:random} introduces the model, the transfer operators,
and the convolution structure.
Section~\ref{s:regularity} defines the variations and establishes Theorems~\ref{thm:A} and~\ref{thm:B}.
Section~\ref{s:ulam} defines the Ulam discretization on a grid of cubes and proves
Theorem~\ref{thm:ulam}.
Section~\ref{s:algorithm} presents the algorithm: the coarse-fine recursion, the
$L^1$ error bounds, their certified computation, and the proof of Theorem~\ref{thm:computability}.
Section~\ref{s:examples} applies the algorithm to the H\'enon map and to two Lorenz maps, and
Section~\ref{s:discussion} discusses the results and the cost of the computation.

\FloatBarrier
\medskip
\noindent\textbf{Acknowledgements.}
These results correspond to the second author's doctoral thesis
at the Universidade Federal do Rio de Janeiro (UFRJ), under the
guidance of M.~J.~Pacifico (UFRJ) and S.~Galatolo
(Universit\`a di Pisa).
R.B.L.\ wishes to thank M.~Monge and the advisors for many
helpful conversations and is grateful to UFRJ and Universit\`a
di Pisa for their hospitality.
I.N.\ thanks Prof.~Y.~Sato for discussions on random dynamical systems and for access to
computational resources.
Claude (Anthropic) was used as an assistant for prose editing and code development.

\section{Random perturbations and transfer operators}
\label{s:random}

Let $M=\mathbb{T}^d=(\mathbb{S}^1)^d$ be the $d$-dimensional
torus, identified with $[0,1)^d$ endowed with Lebesgue measure
$\lambda$.
We denote by $L^1(\lambda)$ the space of integrable functions
$f\colon M\to\mathbb{R}$ with norm $\|f\|_{L^1}=\int_M|f|\,d\lambda$.
Let $\pi\colon\mathbb{R}^d\to\mathbb{T}^d$ be the quotient map
associated with $x\sim y$ whenever $x-y\in\mathbb{Z}^d$.

Throughout we consider a deterministic map $T\colon M\to M$
perturbed by additive i.i.d.\ noise:
\[
  X_{k+1}=\pi(T(X_k)+\Omega_k),\qquad X_0=x,
\]
where $(\Omega_k)_{k\geq 0}$ is a sequence of independent random
variables.

\subsection{Additive noise}

Let $r\in L^1(\mathbb{R}^d)$ be a nonnegative density satisfying
\[
  \supp(r)\subset B_{1/2}(0),\qquad
  \int r\,d\lambda=1,\qquad
  r(x)=r(-x).
\]
Here and below $B_t(0)=\{x\in\mathbb{R}^d:\max_i|x_i|<t\}$ is the ball of radius $t$ in the sup
norm, so that uniform noise on a cube is included.
For noise amplitude $\xi\in(0,1]$, set
$r_\xi(x)=\xi^{-d}r(x/\xi)$, so that
$\supp(r_\xi)\subset B_{\xi/2}(0)$.
Let $\rho_\xi$ denote the induced density on $\mathbb{T}^d$.

We write $T^\omega(x):=\pi(T(x)+\omega)$ for the perturbed map
associated with a realization $\omega\in B_{\xi/2}(0)$.

\subsection{Transfer operators}

Let $p_\xi$ denote the probability measure on $\mathbb{R}^d$ with density $\rho_\xi$.
For a nonsingular map $F\colon M\to M$, its Perron--Frobenius
operator $L_F\colon L^1(\lambda)\to L^1(\lambda)$ is defined by
$L_Ff=d(F_*(f\lambda))/d\lambda$.

\begin{definition}
The \emph{annealed transfer operator} is
$L_\xi\colon L^1(\lambda)\to L^1(\lambda)$, defined by
\[
  L_\xi f=\int L_{T^\omega}f\,dp_\xi(\omega).
\]
\end{definition}

\subsection{Convolution structure}

For $t\in\mathbb{R}^d$, define the translation $\tau_tf(x)=f(\pi(x-t))$
and the convolution $(f*g)(x)=\int_M f(x-t)g(t)\,d\lambda(t)$.
The noise operator is $N_\xi f=\rho_\xi*f$.

\begin{prop}\label{prop:convolution_structure}
$L_\xi = N_\xi L_T$.
\end{prop}

\begin{proof}
By Fubini's theorem,
$L_\xi\phi(x)=\int L_T\phi(x-\omega)\rho_\xi(\omega)\,d\lambda(\omega)
=(\rho_\xi*L_T\phi)(x)$.
\end{proof}

\begin{rmk}
Proposition~\ref{prop:convolution_structure} is the structural
identity underlying all subsequent estimates: it separates the
deterministic transport ($L_T$) from the regularizing
convolution ($N_\xi$), and shows that the regularity of the
stationary density is controlled entirely by $\var(\rho_\xi)$.
\end{rmk}

\subsection{Assumption on the deterministic map}

\begin{assumption}\label{assumption:map}
There exists a finite partition $\mathcal{P}=\{I_i\}_{i=1}^m$
of $M$ such that:
\begin{enumerate}
  \item $\lambda(M\setminus\bigcup_i I_i)=0$;
  \item $T|_{I_i}$ is injective for every $i$;
  \item $|\det DT(x)|>0$ for every $x\in I_i$.
\end{enumerate}
\end{assumption}

\begin{prop}\label{prop:PF_formula}
Under Assumption~\ref{assumption:map},
\[
  L_T\phi(x)=\sum_{i=1}^m
  \frac{\phi(T_i^{-1}(x))}{|\det DT(T_i^{-1}(x))|}
  \chi_{T_i(I_i)}(x)
  \quad\lambda\text{-a.e.}
\]
\end{prop}

\begin{proof}
Classical change-of-variables formula applied on each branch.
\end{proof}

\section{BV regularization and stationary densities}
\label{s:regularity}

In this section we prove the two main analytical results:
BV regularization of the annealed transfer operator
(Theorem~\ref{thm:A}) and existence of stationary densities (Theorem~\ref{thm:B}).
The proofs are self-contained and use only standard properties
of BV functions and convolution.

\subsection{The space of functions of bounded variation}

Let $U\subset\mathbb{R}^d$ be open and $f\in L^1(U)$.
The variation of $f$ on $U$ is
\[
  \|Df\|(U)=\sup_\phi\int_U f\,\divr\phi\,dx,
\]
the supremum over $\phi\in C_c^1(U,\mathbb{R}^d)$ with
$\|\phi\|_\infty\leq 1$.
We write $\var(f)$ for the total variation on $\mathbb{T}^d$ and
$BV(M)$ for the space of functions with $\var(f)<\infty$.

For $i=1,\dots,d$ and $f\in L^1(M)$ we define the \emph{variation of $f$ in the
direction $e_i$}
\[
  \vari{i}(f)=\sup\Bigl\{\int_Mf\,\partial_i\varphi\,d\lambda\ :\
  \varphi\in C^1(M),\ |\varphi|\leq1\Bigr\}.
\]
If $f\in C^1(M)$ then $\vari{i}(f)=\int_M|\partial_if|\,d\lambda$, and in general
$\vari{i}(f)\leq\var(f)\leq\sum_i\vari{i}(f)$.
For the uniform density of the examples the two variations coincide.

\begin{lem}\label{lem:square_variation}
Let $\xi>0$ and $\rho_\xi=\xi^{-d}\chi_{[-\xi/2,\xi/2]^d}$, the uniform density on the cube
of side $\xi$. Then $\vari{i}(\rho_\xi)=2/\xi$ for every $i$, and
$\var(\rho_\xi)=\sum_i\vari{i}(\rho_\xi)=2d/\xi$; for $d=2$, $\var(\rho_\xi)=4/\xi$.
\end{lem}

\begin{proof}
For $\varphi\in C^1(M)$ with $|\varphi|\leq1$, integrating in the direction $e_1$,
\[
  \int\rho_\xi\,\partial_1\varphi\,d\lambda
  =\xi^{-d}\int_{[-\xi/2,\xi/2]^{d-1}}\bigl(\varphi(\tfrac\xi2,y)-\varphi(-\tfrac\xi2,y)\bigr)\,dy
  \leq\frac2\xi,
\]
with equality approached by $\varphi$ close to $\pm1$ near the two faces $x_1=\pm\xi/2$;
the same holds in every direction.
For a vector field $\phi\in C^1(M,\mathbb{R}^d)$ with $|\phi|\leq1$, the divergence theorem
gives $\int\rho_\xi\divr\phi\,d\lambda=\xi^{-d}\int_{\partial[-\xi/2,\xi/2]^d}\phi\cdot n$, which is
at most $\xi^{-d}$ times the area $2d\xi^{d-1}$ of the boundary, that is $2d/\xi$, with
equality approached by $\phi$ close to the outer normal $n$ near each face.
\end{proof}

\begin{prop}\label{prop:bv_properties}
Standard properties of $BV(M)$:
\begin{enumerate}
  \item $\var$ is a seminorm;
  \item if $f\in C^1(M)$, $\var(f)=\int_M|\nabla f|\,d\lambda$;
  \item $BV(M)$ is compactly embedded in $L^1(\lambda)$;
  \item translations preserve variation: $\var(\tau_tf)=\var(f)$;
  \item in dimension one, $BV(\mathbb{S}^1)\subset L^\infty(\lambda)$.
\end{enumerate}
\end{prop}

\subsection{Regularization by convolution and proof of Theorem~\ref{thm:A}: Lasota--Yorke}

{\em Proof of Theorem~\ref{thm:A} (BV regularization)}\label{thm:bv_regularization}
If $\rho\in BV(M)$ and $f\in L^1(\lambda)$, then
$\rho*f\in BV(M)$ and
\[
  \var(\rho*f)\leq 0\cdot\|f\|_{BV} +
  \var(\rho)\,\|f\|_{L^1}.
\]

\begin{proof}
Since $\rho\in BV(M)\subset L^1(\lambda)$ and $f\in L^1(\lambda)$,
Young's convolution inequality gives
$\|\rho*f\|_{L^1}\leq\|\rho\|_{L^1}\|f\|_{L^1}<\infty$.
In particular,
\[
  \int_M\!\int_M|\rho(x-t)|\,|f(t)|\,d\lambda(t)\,d\lambda(x)
  = \|\rho\|_{L^1}\|f\|_{L^1} < \infty,
\]
so Fubini's theorem applies to any interchange of the order of
integration below.
 
Let $\phi\in C_c^1(M,\mathbb{R}^d)$ with $\|\phi\|_\infty\leq 1$.
Writing out the convolution and applying Fubini (justified by
the bound above and the fact that $\divr\phi$ is bounded):
\begin{align*}
  \int_M(\rho*f)(x)\,\divr\phi(x)\,d\lambda(x)
  &= \int_M\!\Bigl(\int_M\rho(x-t)f(t)\,d\lambda(t)\Bigr)
     \divr\phi(x)\,d\lambda(x)\\
  &= \int_M f(t)\Bigl(\int_M\rho(x-t)\divr\phi(x)
     \,d\lambda(x)\Bigr)d\lambda(t).
\end{align*}
 
For fixed $t\in M$, substitute $y=x-t$ in the inner integral.
On the torus, this is a measure-preserving substitution with
$d\lambda(x)=d\lambda(y)$, and $\phi(x)=\phi(y+t)=:\tilde\phi_t(y)$.
Since translation preserves the sup norm,
$\|\tilde\phi_t\|_\infty=\|\phi\|_\infty\leq 1$.
Hence:
\[
  \Bigl|\int_M\rho(x-t)\divr\phi(x)\,d\lambda(x)\Bigr|
  = \Bigl|\int_M\rho(y)\,\divr\tilde\phi_t(y)\,d\lambda(y)\Bigr|
  \leq \var(\rho),
\]
where the last inequality is the definition of $\var(\rho)$
applied to the admissible test function $\tilde\phi_t$.
 
The bound $\var(\tau_t\rho)=\var(\rho)$ used above holds
because, for any $\psi$ with $\|\psi\|_\infty\leq 1$,
\[
  \int_M(\tau_t\rho)(x)\divr\psi(x)\,d\lambda(x)
  = \int_M\rho(y)\divr\psi(y+t)\,d\lambda(y),
\]
and $\psi(\,\cdot\,+t)$ is an admissible test function with the
same sup norm.
Taking the supremum over $\psi$ gives $\var(\tau_t\rho)\leq\var(\rho)$;
the reverse inequality follows by replacing $t$ with $-t$.
 
Inserting this bound into the expression above:
\[
  \Bigl|\int_M(\rho*f)\divr\phi\,d\lambda\Bigr|
  \leq \int_M\var(\rho)\,|f(t)|\,d\lambda(t)
  = \var(\rho)\|f\|_{L^1}.
\]
Taking the supremum over all admissible $\phi$:
\[
  \var(\rho*f)\leq\var(\rho)\|f\|_{L^1}.
\]
For the annealed operator, $L_\xi f = \rho_\xi*(L_T f)$
and $\|L_T f\|_{L^1}\leq\|f\|_{L^1}$ (since $L_T$ preserves
the $L^1$ norm of nonneg\-ative functions), so:
\[
  \var(L_\xi f)
  \leq \var(\rho_\xi)\|L_T f\|_{L^1}
  \leq \var(\rho_\xi)\|f\|_{L^1}.\qedhere
\]
\end{proof}

\subsection{Existence of stationary densities and Proof of Theorem~\ref{thm:B}}

In this section we prove Theorem \ref{thm:B}, that is, we prove that 
the operator $L_\xi\colon L^1(\lambda)\to L^1(\lambda)$ is compact
and admits at least one fixed point (stationary density).

\begin{proof}[Proof of Theorem~\ref{thm:B}]
\vspace{0.1cm}
 
By Theorem~\ref{thm:A}, $\var(L_\xi f)\leq\var(\rho_\xi)\|f\|_{L^1}$
for every $f\in L^1(\lambda)$.
Hence $L_\xi$ maps the unit ball of $L^1(\lambda)$ into the
bounded set $\{g\in BV(M):\var(g)\leq\var(\rho_\xi)\}$.
By the compact embedding $BV(M)\hookrightarrow L^1(\lambda)$
(Proposition~\ref{prop:bv_properties}(3)), this image is relatively compact in
$L^1(\lambda)$, so $L_\xi$ is a compact operator.
 
Define $f_n:=n^{-1}\sum_{k=0}^{n-1}L_\xi^k\mathbf{1}$.
Each $L_\xi^k\mathbf{1}$ is a probability density
($L_\xi$ preserves non-negativity and $\|L_\xi^k\mathbf{1}\|_{L^1}=1$),
so $f_n\geq 0$ and $\|f_n\|_{L^1}=1$.
By the triangle inequality for $\var$ and Theorem~\ref{thm:A}:
\[
  \var(f_n)
  \leq \frac{1}{n}\sum_{k=0}^{n-1}\var(L_\xi^k\mathbf{1})
  \leq \frac{1}{n}\sum_{k=0}^{n-1}\var(\rho_\xi)
       \|L_\xi^{k-1}\mathbf{1}\|_{L^1}
  = \var(\rho_\xi).
\]
Hence $(f_n)$ is bounded in $BV(M)$.
 
Being bounded in $BV(M)$, $(f_n)$ lies in a relatively compact subset of
$L^1(\lambda)$.
Hence there exists a subsequence $(f_{n_j})$ converging in
$L^1(\lambda)$ to some $\tilde f\geq 0$ with
$\|\tilde f\|_{L^1}=1$.
 
We estimate:
\begin{align*}
  \|L_\xi\tilde f - \tilde f\|_{L^1}
  &\leq \|L_\xi\tilde f - L_\xi f_{n_j}\|_{L^1}
      + \|L_\xi f_{n_j} - f_{n_j}\|_{L^1}
      + \|f_{n_j} - \tilde f\|_{L^1}.
\end{align*}
The first term satisfies
$\|L_\xi\tilde f - L_\xi f_{n_j}\|_{L^1}
\leq\|\tilde f - f_{n_j}\|_{L^1}\to 0$
(since $\|L_\xi\|_{L^1\to L^1}=1$).
For the second term, a direct computation gives:
\[
  L_\xi f_n - f_n
  = \frac{1}{n}\Bigl(\sum_{k=1}^{n}L_\xi^k\mathbf{1}
    - \sum_{k=0}^{n-1}L_\xi^k\mathbf{1}\Bigr)
  = \frac{1}{n}(L_\xi^n\mathbf{1} - \mathbf{1}),
\]
so $\|L_\xi f_n - f_n\|_{L^1}
\leq\frac{2}{n}\|\mathbf{1}\|_{L^1}=\frac{2}{n}\to 0$.
The third term tends to $0$ by construction of the subsequence.
Therefore $\|L_\xi\tilde f - \tilde f\|_{L^1}=0$,
i.e.\ $L_\xi\tilde f = \tilde f$ a.e.
 
Suppose $L_\xi$ is mixing with constants $k\geq 1$ and
$\alpha<1$.
If $f_1$ and $f_2$ are two stationary densities, set
$g:=f_1-f_2$.
Then $\int g\,d\lambda=0$ and $L_\xi^k g = g$.
The mixing condition gives
$\|g\|_{L^1} = \|L_\xi^k g\|_{L^1}
\leq\alpha\|g\|_{L^1}$,
which forces $\|g\|_{L^1}=0$, hence $f_1=f_2$ a.e.
\end{proof}

\subsection{Mixing and uniqueness}

\begin{definition}\label{def:mixing}
$L_\xi$ is \emph{mixing} if there exist $n\geq 1$ and
$\alpha\in(0,1)$ such that
$\|L_\xi^n g\|_{L^1}\leq\alpha\|g\|_{L^1}$
for every $g\in L^1$ with $\int g\,d\lambda=0$.
\end{definition}

As shown at the end of the proof of Theorem~\ref{thm:B}, a mixing $L_\xi$ has a unique
stationary density; Section~\ref{s:algorithm} shows how mixing is verified by a
finite computation.

\section{Multidimensional Ulam approximation}
\label{s:ulam}

In this section we define the Ulam discretization on a grid of cubes and prove
Theorem~\ref{thm:ulam}, which collects the four operator-norm estimates on which the
algorithm of Section~\ref{s:algorithm} rests.

\subsection{Ulam discretization}

Let $\mathcal{I}_\delta=\{I_j\}_{j=1}^m$ be the partition of $M=\mathbb{T}^d$ into the
$m=\delta^{-d}$ cubes of side $\delta$ of a uniform grid ($1/\delta\in\mathbb{N}$).
The \emph{Ulam projection} is
$\pi_\delta f=\sum_j\mathbb{E}(f\mid I_j)\chi_{I_j}$,
and the Ulam discretization of $P$ is $P_\delta=\pi_\delta P\pi_\delta$.
We consider
$L_{\delta,\xi}=\pi_\delta N_\xi\pi_\delta L_T\pi_\delta$.

\subsection{Basic approximation estimates and Proof of Theorem~\ref{thm:ulam}}

Throughout the proof we fix a mollifier $\eta\in C_c^\infty(\mathbb{R}^d)$, $\eta\geq0$,
$\int\eta=1$, $\eta(-x)=\eta(x)$, and set $\eta_\varepsilon(x)=\varepsilon^{-d}\eta(x/\varepsilon)$,
acting on $M$ by periodic convolution.

\begin{lem}\label{lem:directional_var}
Let $f\in L^1(M)$ and $f_\varepsilon=\eta_\varepsilon*f$. Then $f_\varepsilon\in C^\infty(M)$,
$f_\varepsilon\to f$ in $L^1$ as $\varepsilon\to0$, and
$\int_M|\partial_if_\varepsilon|\,d\lambda\leq\vari{i}(f)$ for every $i$.
\end{lem}

\begin{proof}
Smoothness and convergence are standard. For $\varphi\in C^1(M)$ with $|\varphi|\leq1$,
$\int f_\varepsilon\,\partial_i\varphi\,d\lambda=\int f\,\partial_i(\eta_\varepsilon*\varphi)\,d\lambda\leq\vari{i}(f)$,
because $|\eta_\varepsilon*\varphi|\leq1$; the supremum over such $\varphi$ is
$\int|\partial_if_\varepsilon|\,d\lambda$.
\end{proof}

\begin{lem}\label{lem:cube}
Let $I=[\alpha,\beta]$, $\delta=\beta-\alpha$, and let $g\in C^1(I)$ have mean $\bar g$ on $I$.
Then $\int_I|g-\bar g|\leq\frac\delta2\int_I|g'|$.
Consequently, if $Q$ is a cube of side $\delta$ and $u\in C^1(Q)$ has mean $u_Q$ on $Q$,
\[
  \int_Q|u-u_Q|\,d\lambda\leq\frac\delta2\sum_{i=1}^d\int_Q|\partial_iu|\,d\lambda .
\]
\end{lem}

\begin{proof}
Writing $g(x)-\bar g=\delta^{-1}\int_I(g(x)-g(y))\,dy$ and $g(x)-g(y)=\int_y^xg'$, and exchanging
the integrals, $g(x)-\bar g=\int_Ig'(t)\,k(x,t)\,dt$, where $k(x,t)=(t-\alpha)/\delta$ for $t<x$ and
$k(x,t)=-(\beta-t)/\delta$ for $t>x$. Hence
\[
  \int_I|g-\bar g|\,dx\leq\int_I|g'(t)|\int_I|k(x,t)|\,dx\,dt
  =\int_I|g'(t)|\,\frac{2(t-\alpha)(\beta-t)}{\delta}\,dt\leq\frac\delta2\int_I|g'| .
\]

Let $Q=I_1\times\dots\times I_d$, $u_0=u$, and for $k=1,\dots,d$ let $u_k$ be the mean of $u$
over the first $k$ coordinates,
$u_k(x)=\delta^{-k}\int_{I_1\times\dots\times I_k}u(y_1,\dots,y_k,x_{k+1},\dots,x_d)\,dy$,
so that $u_d=u_Q$. Then
$\int_Q|u-u_Q|\leq\sum_{k=1}^d\int_Q|u_{k-1}-u_k|$, and $u_k$ is the mean of $u_{k-1}$ in the
variable $x_k$. The one-dimensional inequality on each line parallel to $e_k$ gives
$\int_Q|u_{k-1}-u_k|\leq\frac\delta2\int_Q|\partial_ku_{k-1}|$, and
$\int_Q|\partial_ku_{k-1}|\leq\int_Q|\partial_ku|$, since $\partial_ku_{k-1}$ is a mean of
$\partial_ku$ over the first $k-1$ coordinates.
\end{proof}

The constant $\delta/2$ is sharp: it is approached by functions of $x_1$ alone that jump in
the middle of the cube.

\begin{proof}[Proof of Theorem~\ref{thm:ulam}]

We prove~(i).
Let $f\in BV(M)$ and $f_\varepsilon=\eta_\varepsilon*f$. Lemma~\ref{lem:cube} on each cube and
Lemma~\ref{lem:directional_var} give
\[
  \|(I-\pi_\delta)f_\varepsilon\|_{L^1}
  =\sum_j\int_{I_j}|f_\varepsilon-\mathbb{E}(f_\varepsilon\mid I_j)|\,d\lambda
  \leq\frac\delta2\sum_{i=1}^d\int_M|\partial_if_\varepsilon|\,d\lambda
  \leq\frac\delta2\sum_{i=1}^d\vari{i}(f).
\]
As $\varepsilon\to0$, $f_\varepsilon\to f$ in $L^1$ and $I-\pi_\delta$ is bounded on $L^1$.

\medskip
We prove~(ii).
Let $\rho_\varepsilon=\eta_\varepsilon*\rho_\xi$. For $s\in\mathbb{R}$,
$\rho_\varepsilon(x-se_i)-\rho_\varepsilon(x)=-\int_0^s\partial_i\rho_\varepsilon(x-re_i)\,dr$, so that,
integrating in $x$ and using Lemma~\ref{lem:directional_var},
$\|\tau_{se_i}\rho_\varepsilon-\rho_\varepsilon\|_{L^1}\leq|s|\vari{i}(\rho_\xi)$.
Letting $\varepsilon\to0$, and writing $\tau_v$ as the composition of the translations by
$v_ie_i$, each of which preserves the $L^1$ norm, gives~(ii).

\medskip
We prove~(iii).
For $\varphi\in C^1(M)$ with $|\varphi|\leq1$, Fubini's theorem gives
$\int(\rho_\xi*f)\,\partial_i\varphi\,d\lambda=\int f(t)\int\rho_\xi(x)\,\partial_i\varphi(x+t)\,d\lambda(x)\,d\lambda(t)
\leq\vari{i}(\rho_\xi)\|f\|_{L^1}$, since $\varphi(\cdot+t)$ is again admissible.
This is the argument of Theorem~\ref{thm:A}, direction by direction.

\medskip
We prove~(iv).
Let $f\in L^1(M)$. Since $\mathbb{E}(f\mid I_j)\int_{I_j}\rho_\xi(x-s)\,ds
=\int_{I_j}f(t)\,dt\cdot\delta^{-d}\int_{I_j}\rho_\xi(x-s)\,ds$,
\[
  N_\xi(I-\pi_\delta)f(x)
  =\sum_j\int_{I_j}f(t)\Bigl[\rho_\xi(x-t)-\delta^{-d}\int_{I_j}\rho_\xi(x-s)\,ds\Bigr]d\lambda(t).
\]
Taking the $L^1$ norm in $x$ and using~(ii) with $v=t-s$,
\[
  \|N_\xi(I-\pi_\delta)f\|_{L^1}
  \leq\sum_j\int_{I_j}|f(t)|\;\delta^{-d}\int_{I_j}\sum_{i=1}^d|t_i-s_i|\vari{i}(\rho_\xi)\,ds\,dt ,
\]
and $\delta^{-d}\int_{I_j}|t_i-s_i|\,ds\leq\delta/2$ for $t\in I_j$, the largest value being
on a face of the cube.

\medskip
From estimates~(i) and~(iii),
\[
  \|(I-\pi_\delta)N_\xi f\|_{L^1}
  \leq\frac\delta2\sum_{i=1}^d\vari{i}(N_\xi f)
  \leq\theta_\delta\|f\|_{L^1},
\]
and estimate~(iv) is the second composite bound.
\end{proof}

\section{The algorithm}
\label{s:algorithm}

The stationary density is approximated, with a certified error, as in~\cite{GalatoloEtAl2020a,GalatoloEtAl2016a,GalatoloEtAl2023}: the norms of the powers of the Ulam
discretization on a coarse grid are computed, transferred to finer grids and to
$L_\xi$ by a recursion, and summed into a bound on $\|(I-L_\xi)^{-1}|_V\|_{L^1}$; the
error of a density computed on a fine grid then follows from the estimates of
Theorem~\ref{thm:ulam}.

\subsection{The coarse-fine strategy}

Let $\pi$ be the Ulam projection of the partition $\mathcal{I}_\delta$, and let
$\sigma$ be either the Ulam projection of a partition refining $\mathcal{I}_\delta$ or
the identity, so that $\sigma^2=\sigma$ and $\pi\sigma=\sigma\pi=\pi$.
We compare the coarse operator $L_c:=\pi N_\xi\pi L_T\pi$, whose powers are computed
on the coarse partition, with $\Lambda:=\sigma N_\xi\sigma L_T\sigma$, which is the
Ulam discretization on the finer partition or, for $\sigma=I$, the operator $L_\xi$
itself.
The operators $\pi$, $\sigma$, $N_\xi$ and $L_T$ are contractions of $L^1$ that preserve
the integral, so $L_c$ and $\Lambda$ map $V$ into $V$, and $(\pi-\sigma)g\in V$ for every
$g\in L^1$.

\begin{prop}\label{prop:coarsefine}
Let $\theta_1\geq\|(I-\pi)N_\xi\|_{L^1\to L^1}$,
$\theta_2\geq\|N_\xi(I-\pi)\|_{L^1\to L^1}$, and $C_i\geq\|L_c^i|_V\|_{L^1}$ for
$i\geq0$, with $C_0=1$.
Let $F_0=1$, let $F_1\geq\|\Lambda|_V\|_{L^1}$ (for instance $F_1=1$) and, for
$n\geq1$,
\begin{equation}\label{eq:coarsefine}
  F_{n+1}:=C_nF_1+\theta_1F_n
  +\sum_{i=0}^{n-1}C_i\bigl(\theta_1F_{n-1-i}+\theta_2F_{n-i}\bigr).
\end{equation}
Then $\|\Lambda^n|_V\|_{L^1}\leq F_n$ for every $n\geq0$.
By Theorem~\ref{thm:ulam} one may take $\theta_1=\theta_2=\theta_\delta$.
\end{prop}

This is the recursion of~\cite[Lemma~29 and (36)]{GalatoloEtAl2020a}, written for a partition of
the torus and with the two constants $\theta_1$, $\theta_2$ kept apart; for the coarse-fine
strategy in general see~\cite{GalatoloEtAl2023}.

\begin{proof}
The cases $n=0,1$ are the assumptions.
Let $n\geq1$ and assume $\|\Lambda^j|_V\|_{L^1}\leq F_j$ for $j\leq n$.
Fix $u\in V$ and write
\[
  v:=L_T\sigma u,\qquad G:=L_T\sigma N_\xi\sigma,\qquad A:=\pi N_\xi\pi L_T .
\]
Then $G^jv=L_T\sigma\Lambda^ju$ and $\Lambda^{j+1}u=\sigma N_\xi\sigma G^jv$, so that
$\|\sigma G^jv\|_{L^1}\leq\|\Lambda^ju\|_{L^1}\leq F_j\|u\|_{L^1}$ for $j\leq n$; moreover
$L_c^i=A^i\pi$.
For $i=0,\dots,n$ let $T_i:=A^i\pi N_\xi\sigma G^{n-i}v$.
Since $\pi\sigma=\pi$, we have $T_n=A^n\pi N_\xi\sigma v=L_c^n\Lambda u$ and
$T_0-\Lambda^{n+1}u=(\pi-\sigma)N_\xi\sigma G^nv$; since
$A\pi N_\xi\sigma=\pi N_\xi\pi L_T\pi N_\xi\sigma$ and
$\pi N_\xi\sigma G=\pi N_\xi\sigma L_T\sigma N_\xi\sigma$,
\[
  T_{i+1}-T_i
  =A^i\pi N_\xi\bigl(\pi L_T\pi-\sigma L_T\sigma\bigr)N_\xi\sigma G^{n-1-i}v .
\]
Summing over $i$,
\[
  \Lambda^{n+1}u=L_c^n\Lambda u
  -\sum_{i=0}^{n-1}A^i\pi N_\xi\bigl(\pi L_T\pi-\sigma L_T\sigma\bigr)N_\xi\sigma G^{n-1-i}v
  -(\pi-\sigma)N_\xi\sigma G^nv .
\]
We bound the three terms, using $\pi-\sigma=(\pi-I)\sigma=\sigma(\pi-I)$: the first is
controlled by the norms $C_i$ alone, the last by $\theta_1\geq\|(I-\pi)N_\xi\|_{L^1\to L^1}$, and
each term of the sum by a norm $C_i$ together with $\theta_1$ or with
$\theta_2\geq\|N_\xi(I-\pi)\|_{L^1\to L^1}$.
The first: $\Lambda u\in V$, so $\|L_c^n\Lambda u\|_{L^1}\leq C_nF_1\|u\|_{L^1}$.
The last: $\|\sigma(\pi-I)N_\xi\,\sigma G^nv\|_{L^1}\leq\theta_1F_n\|u\|_{L^1}$.
In the sum write $j=n-1-i$ and
$\pi L_T\pi-\sigma L_T\sigma=\pi L_T(\pi-\sigma)+(\pi-\sigma)L_T\sigma$.
For the first part, $z:=(\pi-\sigma)N_\xi\sigma G^jv=\sigma(\pi-I)N_\xi\,\sigma G^jv$ lies in
$V$ with $\|z\|_{L^1}\leq\theta_1F_j\|u\|_{L^1}$, and
$A^i\pi N_\xi\pi L_Tz=L_c^i(N_\xi\pi L_Tz)$ with $N_\xi\pi L_Tz\in V$, so this term is at
most $C_i\theta_1F_j\|u\|_{L^1}$.
For the second part,
$A^i\pi N_\xi(\pi-\sigma)L_T\sigma N_\xi\sigma G^jv
=L_c^i\bigl(N_\xi(\pi-I)\,\sigma G^{j+1}v\bigr)$, and the argument of $L_c^i$ lies in $V$
with norm at most $\theta_2F_{j+1}\|u\|_{L^1}$, so this term is at most
$C_i\theta_2F_{n-i}\|u\|_{L^1}$.
Adding the bounds gives $\|\Lambda^{n+1}u\|_{L^1}\leq F_{n+1}\|u\|_{L^1}$.
\end{proof}

Since $\Lambda$ maps $V$ into itself,
$\|\Lambda^{i+j}|_V\|_{L^1}\leq\|\Lambda^i|_V\|_{L^1}\|\Lambda^j|_V\|_{L^1}$; each $F_{n+1}$
may therefore be replaced by $\min(F_{n+1},F_nF_1)$ before the next step of the
recursion, and beyond the last computed $C_i$ one may use
$\|\Lambda^{i+j}|_V\|_{L^1}\leq F_iF_j$.

\subsection{Computable error bounds}

Proposition~\ref{prop:coarsefine} yields the following consequences.

\begin{enumerate}
\item[(a)] The numbers $F_n$ are computed from the norms $C_i$ of the coarse operator and bound the
powers of the Ulam discretization on any finer partition and, with $\sigma=I$, those of
$L_\xi$.
\item[(b)] If $F_k<1$ for some $k$ with $\sigma=I$, then $L_\xi$ is mixing
(Definition~\ref{def:mixing}), its stationary density is unique, and
\[
  \bigl\|(I-L_\xi)^{-1}|_V\bigr\|_{L^1\to L^1}
  \leq\frac{1}{1-F_k}\sum_{j=0}^{k-1}F_j ,
\]
since $\|L_\xi^{mk+j}|_V\|_{L^1}\leq F_k^mF_j$, summing over $m\geq0$ and $0\leq j<k$.
\item[(c)] The same bound with $\sigma=\pi_\gamma$, or the norms $C_i$ themselves when the
partition is not refined, bounds $\|(I-L_{\gamma,\xi})^{-1}|_V\|_{L^1}$; either
bound turns the defects of Proposition~\ref{prop:l1error} into an $L^1$
error bound on the stationary density.
\end{enumerate}

\begin{prop}\label{prop:l1error}
Let $P:=\pi N_\xi\pi L_T\pi$ be the Ulam discretization on a partition with Ulam
projection $\pi$, and let $\theta_1$, $\theta_2$ be as in
Proposition~\ref{prop:coarsefine}.
\begin{enumerate}
\item If $\Sigma_P\geq\|(I-P)^{-1}|_V\|_{L^1\to L^1}$ and $f_P$ is a stationary density of
  $P$, then
  $\|f_\xi-f_P\|_{L^1}\leq\Sigma_P\,(2\theta_1+\theta_2)$.
  If moreover $\tilde f$, $\varepsilon_1$, $\varepsilon_2$ are as in~(2), then
  $\|f_P-\tilde f\|_{L^1}\leq\Sigma_P\,\varepsilon_1/(1-\varepsilon_2)+\varepsilon_2$.
\item If $\Sigma\geq\|(I-L_\xi)^{-1}|_V\|_{L^1\to L^1}$, and $\tilde f\geq0$ is constant on
  the elements of the partition with $\|P\tilde f-\tilde f\|_{L^1}\leq\varepsilon_1$ and
  $|\int\tilde f\,d\lambda-1|\leq\varepsilon_2<1$, then
  \[
    \|f_\xi-\tilde f\|_{L^1}\leq
    \Sigma\Bigl(\theta_1+\theta_2+\frac{\varepsilon_1}{1-\varepsilon_2}\Bigr)+\varepsilon_2 .
  \]
\end{enumerate}
\end{prop}

\begin{proof}
Both parts rest on the decomposition
\[
  L_\xi-P=(I-\pi)N_\xi L_T+\pi N_\xi(I-\pi)L_T+\pi N_\xi\pi L_T(I-\pi),
\]
whose first two terms have $L^1$ norm at most $\theta_1$ and $\theta_2$.

(1) The difference $f_\xi-f_P$ lies in $V$, and
$(I-P)(f_\xi-f_P)=f_\xi-Pf_\xi=(L_\xi-P)f_\xi$.
The first two terms of the decomposition applied to $f_\xi$ give at most
$\theta_1+\theta_2$, as $\|f_\xi\|_{L^1}=1$; for the third,
$(I-\pi)f_\xi=(I-\pi)N_\xi L_Tf_\xi$ has norm at most $\theta_1$.
For the second claim, with $m$ and $u$ as in~(2), $u-f_P\in V$ and
$(I-P)(u-f_P)=u-Pu$, of norm at most $\varepsilon_1/(1-\varepsilon_2)$; and
$\|\tilde f-u\|_{L^1}\leq\varepsilon_2$.

(2) Let $m=\int\tilde f\,d\lambda\geq1-\varepsilon_2>0$ and $u=\tilde f/m$, a probability
density with $\pi u=u$. Then $u-f_\xi\in V$ and
\[
  (I-L_\xi)(u-f_\xi)=(u-Pu)+(P-L_\xi)u .
\]
The first term has norm $\|P\tilde f-\tilde f\|_{L^1}/m\leq\varepsilon_1/(1-\varepsilon_2)$;
in the second the third term of the decomposition vanishes, as $(I-\pi)u=0$, and the
other two give at most $\theta_1+\theta_2$.
Hence $\|u-f_\xi\|_{L^1}\leq\Sigma(\theta_1+\theta_2+\varepsilon_1/(1-\varepsilon_2))$, and
$\|\tilde f-u\|_{L^1}=|m-1|\,\|u\|_{L^1}\leq\varepsilon_2$.
\end{proof}

\subsection{Proof of Theorem~\ref{thm:computability}}

\begin{proof}[Proof of Theorem~\ref{thm:computability}]
The numbers $F_n$ of the statement are those of~\eqref{eq:coarsefine} with
$\theta_1=\theta_2=\theta_{\delta_0}$, which is allowed by Theorem~\ref{thm:ulam}, and $F_1=1$.
By Proposition~\ref{prop:coarsefine} with $\sigma=I$, they bound
$\|L_\xi^n|_V\|_{L^1}$; since $F_k<1$, $L_\xi$ is mixing, its stationary density is unique
as shown at the end of the proof of Theorem~\ref{thm:B}, and item~(b) gives $\|(I-L_\xi)^{-1}|_V\|_{L^1}\leq\Sigma$.
With $\sigma=\pi_\delta$, Proposition~\ref{prop:coarsefine} gives the same numbers $F_n$
as bounds on the powers of $L_{\delta,\xi}$ on $V$, and the argument of item~(b) gives $\|(I-L_{\delta,\xi})^{-1}|_V\|_{L^1}\leq\Sigma$.
Proposition~\ref{prop:l1error}(1), applied to $P=L_{\delta,\xi}$ with
$\theta_1=\theta_2=\theta_\delta$ of Theorem~\ref{thm:ulam}, gives
$\|f_\xi-f_{\delta,\xi}\|_{L^1}\leq3\Sigma\theta_\delta$.
\end{proof}

\subsection{Certified computation}
\label{ss:computation}

We describe how each quantity entering Propositions~\ref{prop:coarsefine}
and~\ref{prop:l1error} is computed for $d=2$, on the grid of side $\delta$ with $n$ cells.
A function constant on the cells is identified with the vector of its masses on the cells,
so that its $L^1$ norm is the $\ell^1$ norm of the vector; $e_j$ denotes the vector of the
density of mass one on the cell $I_j$.
All operations on the bounds are carried out with rounding upward.
We write $\gamma_m=m\mathbf{u}/(1-m\mathbf{u})$, with $\mathbf{u}=2^{-53}$ the unit roundoff,
for the bound on the relative error of a sum of $m$ products computed in floating
point~\cite[Section~3.1]{Higham1996}.

\paragraph{The deterministic part.}
The matrix of $\pi_\delta L_T\pi_\delta$ has entries
$L_{ij}=\lambda(I_j\cap T^{-1}I_i)/\lambda(I_j)$.
Each cell $I_j$ is quadrisected recursively, and the image of each piece is enclosed in
interval arithmetic; a piece whose image lies in a single cell contributes its mass exactly and
is not subdivided further, and the others are subdivided down to a fixed depth, recorded with
each enclosure in the dataset~\cite{PacificoEtAl2026}.
For both maps of Section~\ref{s:examples} one coordinate of $T(x,y)$ depends on $x$ alone
and the other is monotone in $y$, so the part of a piece sent into a cell is bounded by
integrals in $x$ of the inverse, in $y$, of the coordinate that depends on $y$; these
integrals are enclosed in closed form.
The result is a pair of nonnegative matrices $L_{lo}$, $U$ with
$L_{lo}\leq L\leq L_{lo}+U$ entrywise.

\paragraph{The noise.}
For the uniform density on $[-\xi/2,\xi/2]^2$, the matrix $N$ of $\pi_\delta N_\xi\pi_\delta$ is the
tensor product of the matrices of the one-dimensional operators $\pi_\delta N_\xi\pi_\delta$
on the circle, one for each coordinate.
With $s=\xi/\delta\geq2$ the width of the noise measured in cells, the one-dimensional matrix
has the entry $w_{i-j}$ in row $i$ and column $j$, indices modulo the number of cells, where
\[
  w_t=\frac{F(s/2-t)-F(-s/2-t)}{s},
  \qquad
  F(x)=\int_{-\infty}^x\max(0,1-|y|)\,dy ;
\]
the function $\max(0,1-|y|)$ is the density of the difference of two independent points
uniformly distributed in a cell, in units of $\delta$.
Hence $w_t=1/s$ for $|t|\leq\lfloor s/2\rfloor-1$, the four offsets
$t=\pm\lfloor s/2\rfloor$ and $t=\pm(\lfloor s/2\rfloor+1)$ carry weights in $[0,1/s]$, and
all other entries vanish; the width $s$ need not be an integer.
The matrix $N$ is nonnegative, with unit row and column sums.
For the amplitudes of Section~\ref{s:examples}, $s$ and the four boundary weights are
dyadic rationals, so every entry of $N$ is exact in floating point, and rounding occurs only
in the products: each entry of a product by the one-dimensional matrix passes through at
most $p=\max(2\lfloor s/2\rfloor+1,5)$ roundings~\cite[Section~3.1]{Higham1996}, and
$|\mathrm{fl}(Nv)-Nv|\leq\gamma_NN|v|$ entrywise with
$\gamma_N=(1+\gamma_{p_1})(1+\gamma_{p_2})-1$, $p_1$, $p_2$ the values of $p$ for the two
coordinates.

\paragraph{The products.}
Let $\hat L=L_{lo}+U/2$, let $E_{ij}=\max(\hat L_{ij}-(L_{lo})_{ij},(L_{lo}+U)_{ij}-\hat L_{ij})$,
so that $|\hat L-L|\leq E$ entrywise, let $w$ be the largest number of nonzero entries in a
row or a column of $\hat L$, and let $\gamma_N$ be as above.
The product $P y=NLy$ is evaluated as $\mathrm{fl}(N\,\mathrm{fl}(\hat Ly))$, and
\begin{equation}\label{eq:rounding}
  \|\mathrm{fl}(N\,\mathrm{fl}(\hat Ly))-Py\|_{1}\leq\eta_1\|y\|_1+\eta_A,
  \qquad
  \eta_1=\|E\|_1+\|\hat L\|_1\bigl(\gamma_w+\gamma_N(1+\gamma_w)\bigr),
\end{equation}
where $\|\cdot\|_1$ on matrices is the largest column sum and
$\eta_A=4n(w+p_1+p_2)\,2^{-1074}$, with $2^{-1074}$ the smallest subnormal number, bounds the contribution of
underflow~\cite{Higham1996}; for the grids of Section~\ref{s:examples} it is below $10^{-300}$.
Indeed, $\mathrm{fl}(\hat Ly)=\hat Ly+e_1$ with $\|e_1\|_1\leq\gamma_w\|\hat L\|_1\|y\|_1$;
$\mathrm{fl}(Nv)=Nv+e_2$ with $\|e_2\|_1\leq\gamma_N\|v\|_1$ for
$v=\mathrm{fl}(\hat Ly)$, $\|v\|_1\leq(1+\gamma_w)\|\hat L\|_1\|y\|_1$; and
$\mathrm{fl}(N\,\mathrm{fl}(\hat Ly))-NLy=N(\hat L-L)y+Ne_1+e_2$, with
$\|N(\hat L-L)y\|_1\leq\|E\|_1\|y\|_1$ and $\|N\|_1=1$.

\paragraph{The norms $C_j$.}
For $v\in V$ and any vector $u$, $P^jv=\sum_iv_iP^je_i=\sum_iv_i(P^je_i-u)$, because
$\sum_iv_i=0$; the vector $u$ need not be invariant, and
\[
  \|P^j|_V\|_{L^1}\leq\max_i\|P^je_i-u\|_1 ,
\]
as in~\cite{GalatoloEtAl2023}.
We take for $u$ the density computed on the same grid.
Each column is iterated in floating point, $x_0=e_i$ and
$x_{j+1}=\mathrm{fl}(N\,\mathrm{fl}(\hat Lx_j))$; by~\eqref{eq:rounding} and
$x_{j+1}-P^{j+1}e_i=(x_{j+1}-Px_j)+P(x_j-P^je_i)$, the errors
$\varepsilon_j\geq\|x_j-P^je_i\|_1$ satisfy $\varepsilon_0=0$ and
$\varepsilon_{j+1}=\eta_1\|x_j\|_1+\eta_A+\|L_{lo}+U\|_1\varepsilon_j$, since
$\|P\|_1\leq\|L_{lo}+U\|_1$.
Then $C_j=\max_i(\|x_j-u\|_1+\varepsilon_j)\geq\|P^j|_V\|_{L^1}$.

\paragraph{The bound $\Sigma$.}
The recursion~\eqref{eq:coarsefine} is evaluated with the $C_j$ of the coarse grid and
$\theta_1=\theta_2=\theta_{\delta_0}$; since every operator involved has norm at most one on
$V$, each $F_j$ and $C_j$ may be replaced by $\min(1,F_j)$ and $\min(1,C_j)$.
The bound $\Sigma$ of item~(b) is taken at the $k$ with $F_k<1$ that makes it smallest.

\paragraph{The computed density.}
On the fine grid a nonnegative vector $\tilde f$ is computed by iterating the product from
the uniform density until it stabilizes.
By~\eqref{eq:rounding}, $\varepsilon_1:=\|\mathrm{fl}(N\,\mathrm{fl}(\hat L\tilde f))-\tilde f\|_1
+\eta_1\|\tilde f\|_1+\eta_A\geq\|P\tilde f-\tilde f\|_{L^1}$, and
$\varepsilon_2\geq|\sum_i\tilde f_i-1|$ is the mass defect, both rounded upward.

\subsection{Summary of the algorithm}

In summary, the bounds of Table~\ref{tab:bounds} are obtained as follows.
\begin{enumerate}
\item Choose a coarse grid of side $\delta_0$ and a fine grid of side $\delta$.
\item On the coarse grid, enclose the matrix of the deterministic part, compute a
  density $u$, and bound $C_j\geq\|L_{\delta_0,\xi}^j|_V\|_{L^1}$ for $j\leq M$ by iterating
  every column.
\item Evaluate the recursion~\eqref{eq:coarsefine} with $\theta_{\delta_0}$; if some $F_k<1$,
  compute $\Sigma$, which bounds $\|(I-L_\xi)^{-1}|_V\|_{L^1}$ and the same norm for the
  Ulam discretization on every finer grid.
\item On the fine grid, enclose the matrix of the deterministic part, compute $\tilde f$
  and its residuals $\varepsilon_1$, $\varepsilon_2$.
\item Proposition~\ref{prop:l1error}(1) and~(2), with $\Sigma$ and
  $\theta_1=\theta_2=\theta_\delta$, bound $\|f_\xi-\tilde f\|_{L^1}$.
\end{enumerate}

\section{Examples}
\label{s:examples}

We consider random perturbations of three maps of the torus.

\subsection{The H\'enon map}
\label{ss:henon}

The first is a random perturbation of the H\'enon map
\[
  H(X,Y)=(1-AX^2+Y,\;BX),\qquad A=\tfrac75,\ B=\tfrac3{10},
\]
in the coordinates $X=\tfrac32x$, $Y=\tfrac12y$, which send $[-1,1]^2$ to a
box containing the attractor; that is,
\[
  F(x,y)=\Bigl(\tfrac23\bigl(1-A(\tfrac32x)^2+\tfrac12y\bigr),\;\tfrac{9}{10}x\Bigr)
\]
on $[-1,1]^2$ with periodic boundary conditions.
The left panel of Figure~\ref{fig:overview_henon} shows an orbit of $F$.
The computations for this map are in the worked example \texttt{docs/literate/henon.jl} of RigorousUlam2D.jl (Section~\ref{ss:data}).

\subsection{A Lorenz-like map with contracting fibres}
\label{ss:lorenzlike}

The second is a random perturbation of a two-dimensional Lorenz-like map with contracting fibres,
$F(x,y)=(T(x),G(x,y))$ on the torus $[-\tfrac12,\tfrac12)^2$ with periodic boundary
conditions, where
\[
T(x)
=
\begin{cases}
\alpha |x|^s-\tfrac12, & x<0,\\
\tfrac12-\alpha |x|^s, & x>0,
\end{cases}
\]
and
\[
G(x,y)
=
\begin{cases}
-y|x|^r+\tfrac14, & x<0,\\
\phantom{-}y|x|^r-\tfrac14, & x>0,
\end{cases}
\]
with $s=\tfrac12$, $r=3$ and $\alpha=\tfrac{13}{10}$, a map of the kind studied
in~\cite{GalatoloNisoli2016}.
Figure~\ref{fig:overview_lorenzlike} shows the graph of $T$ and the image of the torus under $F$.
The computations for this map are in the worked example \texttt{docs/literate/lorenz\_like.jl} of RigorousUlam2D.jl (Section~\ref{ss:data}).

\subsection{A contracting Lorenz map}
\label{ss:clorenz}

The third is a random perturbation of a contracting Lorenz map,
$F(x,y)=(T(x),G(x,y))$ on the torus $[-\tfrac12,\tfrac12)^2$ with periodic boundary
conditions, where
\[
T(x)=
\begin{cases}
\tfrac12-\rho x^2, & x<0,\\
\rho x^2-\tfrac12, & x>0,
\end{cases}
\qquad
G(x,y)=
\begin{cases}
-yx^6+\tfrac14, & x<0,\\
\phantom{-}yx^6-\tfrac14, & x>0,
\end{cases}
\]
with $\rho=\tfrac{18}{5}$; the first component is increasing on each branch, with
$|T'(x)|=2\rho|x|$, so that its critical exponent is $2$, and the fibres contract like
$|x|^6$.
Random perturbations of contracting Lorenz maps of this kind by additive noise whose density has bounded
variation are studied in~\cite{BlumenthalNisoli2022}, where noise induced order is established
for fibre-contracting skew products over a non-uniformly expanding base and applied to the
Poincar\'e map of the contracting geometric Lorenz flow.
Figure~\ref{fig:overview_clorenz} shows the graph of $T$ and the image of the torus under $F$.
The computations for this map are in the worked example \texttt{docs/literate/contracting\_lorenz.jl} of RigorousUlam2D.jl (Section~\ref{ss:data}).

\subsection{Certified bounds}

All three carry additive uniform noise on the square $[-\xi/2,\xi/2]^2$ of side
$\xi\in\{\tfrac{13}{128},\tfrac{51}{256},\tfrac{51}{128},\tfrac{77}{128}\}$, so that
$\var(\rho_\xi)=\vari{1}(\rho_\xi)+\vari{2}(\rho_\xi)=4/\xi$ (Lemma~\ref{lem:square_variation})
and $\theta_\delta=2\delta/\xi$ in Theorem~\ref{thm:ulam}.

Table~\ref{tab:bounds} gives the bounds of Proposition~\ref{prop:l1error} at depth
$d=12$ (cells of side $h=2^{-11}$ for H\'enon and $2^{-12}$ for Lorenz) for every map
and amplitude at which the recursion of Proposition~\ref{prop:coarsefine} reaches
$F_k<1$; Figures~\ref{fig:dens_lorenzlike}, \ref{fig:dens_clorenz} and~\ref{fig:dens_henon} show the
computed densities $\tilde f$.
The norms $C_i$ are computed on the grid of depth $d_c$; $\Sigma_V$ bounds
$\|(I-L_c)^{-1}|_V\|_{L^1}$ from them, and $\Sigma$ is the bound of item~(b), from the
recursion, on $\|(I-\Lambda)^{-1}|_V\|_{L^1}$ both for the Ulam operator of depth $12$
and for $L_\xi$, with $\theta_1=\theta_2=\theta_{\delta}$ of Theorem~\ref{thm:ulam}.
For H\'enon the recursion does not reach $F_k<1$ at $\xi=\uncert{\tfrac{13}{128}}$ from
$d_c=8$, nor at $\xi=\uncert{\tfrac{51}{256}}$ from $d_c=8$ or $d_c=9$.
These pairs have no certified bound; the cost of a finer coarse grid, and its growth as $\xi$
decreases, are discussed in Section~\ref{s:discussion}.

\begin{proof}[Proof of Theorem~\ref{thm:cap}]
For each row of Table~\ref{tab:bounds} the computation of Section~\ref{ss:computation} was
carried out with RigorousUlam2D.jl~\cite{Nisoli2026c}, with every bound rounded upward: the norms $C_j$ on the grid of depth $d_c$,
the recursion~\eqref{eq:coarsefine} with $\theta_1=\theta_2=\theta_{\delta_0}$, which reaches
$F_k<1$, the bound $\Sigma$, and the residuals $\varepsilon_1$, $\varepsilon_2$ of $\tilde f$
on the grid of depth $12$.
By Proposition~\ref{prop:coarsefine} with $\sigma=I$, $L_\xi$ is mixing, and its stationary
density is unique, as shown at the end of the proof of Theorem~\ref{thm:B}.
The column ``direct'' is the bound of Proposition~\ref{prop:l1error}(1), with
$\Sigma_P=\Sigma$ (Proposition~\ref{prop:coarsefine} with $\sigma=\pi_\delta$ and item~(b)),
added to the bound on $\|f_P-\tilde f\|_{L^1}$ given there; the column ``swapped'' is the
bound of Proposition~\ref{prop:l1error}(2).
\end{proof}

\subsection{The computed densities}
\label{ss:data}

The computations of this section were carried out with the Julia package RigorousUlam2D.jl~\cite{Nisoli2026c},
\url{https://github.com/orkolorko/RigorousUlam2D.jl}, whose directory \texttt{docs/literate}
holds one worked example for each of the three maps, regenerating its rows of
Table~\ref{tab:bounds}; every record in the dataset~\cite{PacificoEtAl2026} names the commit of
the package that produced it, and the file \texttt{docs/commit-map.txt} of the repository maps
these commits to its published history.
The densities $\tilde f$ of Theorem~\ref{thm:cap} are stored in the dataset, one
HDF5 file per row of Table~\ref{tab:bounds}.
Each file holds the dataset \texttt{masses}, the vector of the masses of $\tilde f$ on the
$2^{24}$ cells of the grid of depth $12$, the cell in column $i_x$ and row $i_y$ at position
$(i_x-1)2^{12}+i_y$, so that on each cell $\tilde f$ is the mass of the cell divided by its area;
its attributes give the map, the depth, the half-width $\xi/2$ of the noise, the domain and this
ordering.
The files and their SHA-256 hashes are:
{\footnotesize
\begin{itemize}
\item Lorenz-like, $\xi=77/128$: \texttt{figures.density\_lorenz\_a77-256\_d12.54dff0a.ibis.h5},\\
  SHA-256 \texttt{690198dc27d06a72968262a4c8abb3c89daa8d817620bb839915784e690698c1}
\item Lorenz-like, $\xi=51/128$: \texttt{figures.density\_lorenz\_a51-256\_d12.54dff0a.ibis.h5},\\
  SHA-256 \texttt{703a55f139f3a5538f8b588c02cfe94a639b42884d78126ea01d8e0d8106fc7c}
\item Lorenz-like, $\xi=51/256$: \texttt{figures.density\_lorenz\_a51-512\_d12.54dff0a.ibis.h5},\\
  SHA-256 \texttt{5745209aa9db865deea1b7392aba592a218b57180da6d21a288b3a3228b6fc2d}
\item Lorenz-like, $\xi=13/128$: \texttt{figures.density\_lorenz\_a13-256\_d12.54dff0a.ibis.h5},\\
  SHA-256 \texttt{c73678b9f0cbc712b9ac871113d6f3458ea62563987757903aef10fdce17dd30}
\item contracting Lorenz, $\xi=77/128$: \texttt{figures.density\_mlorenz\_rho18-5\_a77-256\_d12.54dff0a.ibis.h5},\\
  SHA-256 \texttt{a1665c4bf50a598e8b43b72d50b18279f3cfc5c49df4afe2a481d0dafc1feabf}
\item contracting Lorenz, $\xi=51/128$: \texttt{figures.density\_mlorenz\_rho18-5\_a51-256\_d12.54dff0a.ibis.h5},\\
  SHA-256 \texttt{73554a1722ddaf37bcc4a3f2230d12f3f2ff502af560d90cfa8ac93e7def7d59}
\item contracting Lorenz, $\xi=51/256$: \texttt{figures.density\_mlorenz\_rho18-5\_a51-512\_d12.54dff0a.ibis.h5},\\
  SHA-256 \texttt{c60b9803cb0da2f467647f4ed4cb95fdf16afd8322b6dea24d54501ac1e09222}
\item contracting Lorenz, $\xi=13/128$: \texttt{figures.density\_mlorenz\_rho18-5\_a13-256\_d12.fb62b20.ibis.h5},\\
  SHA-256 \texttt{c83ab089fb5ed42d62421abd9ba9014851e24ba6f57b42cd41ec835e0df950f8}
\item H\'enon, $\xi=77/128$: \texttt{figures.density\_henon\_a77-256\_d12.54dff0a.ibis.h5},\\
  SHA-256 \texttt{7eb5edc48925d84eb9357c2e04cebfd589953ba1df42bd35f0780bcbdd6b8eeb}
\item H\'enon, $\xi=51/128$: \texttt{figures.density\_henon\_a51-256\_d12.54dff0a.ibis.h5},\\
  SHA-256 \texttt{aff77dfcc8766d050f6f1275e40d5ecdc55d42abc25308cab139df44912d5bad}
\end{itemize}
}

\section{Discussion}
\label{s:discussion}

The method of this paper turns the regularization by noise of bounded variation into a
certified approximation of the stationary density of a map of the torus: the estimates of
Theorem~\ref{thm:ulam} hold in every dimension, the coarse-fine recursion transfers a contraction
computed on one grid to every finer grid and to $L_\xi$ (Theorem~\ref{thm:computability}), and
the error of a density computed on the fine grid follows from its residuals
(Proposition~\ref{prop:l1error}).
In dimension two the computation certifies the stationary density at depth $12$, on $2^{24}$
cells, for ten pairs of map and noise size (Theorem~\ref{thm:cap}).

The cost lies in the norms $C_j$ on the coarse grid, for which every one of the $4^{d_c}$
columns is iterated $150$ times.
With $16$ threads, the computation took between $2554$ and $3425$ seconds at depth $d_c=8$
($65536$ columns), depending on the map and on the machine, and between $57892$ and $71459$
seconds, about sixteen to twenty hours, at depth $d_c=9$ ($262144$ columns), about $25$ times
as long; with $32$ threads, $508541$ seconds, about six days, at depth $d_c=10$ ($1048576$
columns).
The density on the fine grid is obtained by a power iteration, and the coarse-fine recursion
avoids any computation of norms there.
For the H\'enon map at $\xi\in\{\uncert{\tfrac{13}{128}},\uncert{\tfrac{51}{256}}\}$, the coarse
grids we used do not certify a contraction; a coarse grid of depth $10$ has four times as many columns as one of
depth $9$, each iterated on a finer grid.
The same cost governs the approach to the limit of small noise, at a parameter where the map is
stochastically stable: for uniform noise on a box $\theta_{\delta_0}=d\,\delta_0/\xi$, so keeping
$\theta_{\delta_0}$ fixed requires a coarse grid whose side $\delta_0$ is proportional to $\xi$,
so that the number of its columns grows like $\xi^{-d}$.
For finer grids, and for tori of dimension higher than two, the reverse Ritz inclusion
of~\cite{Nisoli2026b} is a tool for further work: it reaches an operator only through its action
on vectors and that of its adjoint and, from its compression to a subspace of finite dimension
and upper bounds on the norms of the three remaining blocks, bounds its resolvent and counts its
eigenvalues with algebraic multiplicity outside a disc.

\bibliographystyle{plain}
\bibliography{refs}

\end{document}